\documentclass[review,hidelinks,onefignum,onetabnum]{siamart251216}

\usepackage{lipsum}
\usepackage{amsfonts}
\usepackage{graphicx}
\usepackage{epstopdf}
\usepackage{algorithmic}
\usepackage{lineno}
\ifpdf
  \DeclareGraphicsExtensions{.eps,.pdf,.png,.jpg}
\else
  \DeclareGraphicsExtensions{.eps}
\fi

\newsiamremark{remark}{Remark}
\newsiamremark{hypothesis}{Hypothesis}
\crefname{hypothesis}{Hypothesis}{Hypotheses}
\newsiamthm{claim}{Claim}
\newsiamremark{fact}{Fact}
\crefname{fact}{Fact}{Facts}

\headers{Stochastic Control of Sweeping Processes}{J. G. Garrido, F. J. Silva, and E. Vilches}

\title{Hamilton--Jacobi--Bellman Equations for Controlled Stochastic Sweeping Processes\thanks{Submitted to the editors DATE.
}}

\author{Juan Guillermo Garrido\thanks{Departamento de Ingenier\'ia Matem\'atica,  Universidad de Chile, Santiago, Chile. (\email{ jgarrido@dim.uchile.cl}).}
\and Francisco J. Silva\thanks{Faculté des Sciences et Techniques, Université de Limoges, Limoges, France. (\email{francisco.silva@unilim.fr}).}
\and Emilio Vilches\thanks{Instituto de Ciencias de la Ingeniería, Universidad de O'Higgins, Rancagua, Chile. 
(\email{emilio.vilches@uoh.cl}).}}

\usepackage{amsopn}

\ifpdf
\hypersetup{
  pdftitle={An Example Article},
  pdfauthor={D. Doe, P. T. Frank, and J. E. Smith}
}
\fi

\makeatletter
\def\namedlabel#1#2{\begingroup
	#2%
	\def\@currentlabel{#2}%
	\phantomsection\label{#1}\endgroup
}
\makeatother

\usepackage{bbm}
\usepackage{todonotes}

\usepackage{mathrsfs}
\usepackage{fix-cm}
\usepackage{amsmath}
\usepackage{amssymb}
\usepackage{latexsym}
\usepackage{dsfont}
\usepackage{xcolor}
\usepackage{hyperref}
\usepackage{cleveref}
\usepackage{cite}
\usepackage{enumitem}
\usepackage{caption}
\usepackage{todonotes}

\renewcommand{\H}{\mathcal{H}}
\newcommand{\R}{\mathbb{R}}

\newcommand{\N}{\mathbb{N}}
\newcommand{\tto}{\rightrightarrows}
\newcommand{\gph}{\operatorname{gph}}

\renewcommand{\epsilon}{\varepsilon}
\def \B{\mathbb{B}}

\newcommand{\cl}{{\operatorname{cl}}}
\newcommand{\inte}{{\text{int }}}
\newcommand{\bd}{{\text{bdry }}}

\DeclareMathOperator{\Proj}{Proj}
\DeclareMathOperator{\proj}{proj}
\DeclareMathOperator{\var}{var}
\newcommand{\qedsym}{\hfill$\square$}

\nolinenumbers
\begin{document}

\maketitle

\begin{abstract}
In this work, we develop a Hamilton--Jacobi--Bellman (HJB) approach for a stochastic optimal control problem governed by a sweeping process driven by a uniformly prox-regular, Hausdorff-continuous moving set. Under suitable geometric assumptions, we characterize the value function of a Bolza-type problem as the unique viscosity solution of a second-order HJB equation with homogeneous Neumann-type boundary conditions.
\end{abstract}



\section{Introduction}

The sweeping process is a first-order differential inclusion involving the
normal cone to a moving set. Introduced in the 1970s by J.--J. Moreau
(see, e.g., \cite{MO1,MO2,MR508661}), it was motivated by quasi-static
evolutions in elastoplasticity and contact mechanics. Since then, it has
been used to model dynamical systems with time-dependent constraints,
notably in nonsmooth mechanics, crowd motion
(see, e.g., \cite{Brogliato-M,Maury-Venel}), and electrical circuits
\cite{Acary-Bon-Bro-2011}. In its simplest perturbed form, the sweeping
process reads
\begin{equation}\label{sp111111}
  \left\{
  \begin{aligned}
    \dot{x}(t)&\in f(t,x(t))-N^P(C(t);x(t))
       &&\text{for a.e. }t\in[0,T],\\
    x(0)&=x_0\in C(0),
  \end{aligned}
  \right.
\end{equation}
where $C\colon[0,T]\tto\R^d$ is a set-valued mapping,
$f\colon[0,T]\times\R^d\to\R^d$ is a given perturbation, and
$N^P(C(t);x(t))$ denotes the proximal normal cone to $C(t)$ at
$x(t)\in C(t)$. The theory has been developed for convex and, more
generally, uniformly prox-regular moving sets
(see, e.g., \cite{MR1994056}).

Stochastic perturbations of sweeping processes with time-dependent sets
have also received considerable attention. The corresponding dynamics
take the form
\begin{equation}\label{SDE-reflected}
  dX_t\in-N^P(C(t);X_t)+f(t,X_t)\,dt+\sigma(t,X_t)\,dB_t,
  \qquad X_0=x\in C(0),
\end{equation}
where $x$ is a deterministic initial state, $B$ is a Brownian motion,
and $f,\sigma$ are suitable, possibly random, coefficients.
When $C(t)\equiv C$, this is an SDE with normal
reflection, formulated through the classical Skorokhod problem
\cite{MR745330,MR873889}. For moving sets, existence results
have been established for stochastic sweeping processes
\cite{MR2812587}, including convex constraints \cite{MR3509666}
and, more recently, Hausdorff-continuous uniformly prox-regular
constraints \cite{sto-sweep-proc2026}. Oblique reflection in
time-dependent domains is treated in \cite{MR2683628}, which
establishes existence for the Skorokhod problem and constructs weak
solutions to reflected SDEs. Uniform prox-regularity alone does not
ensure well-posedness in the stochastic setting; additional geometric
conditions are needed \cite{MR2812587}.

Optimal control of deterministic sweeping processes has been studied
through open-loop formulations and necessary optimality conditions;
see, for instance,  \cite{MR2918251,MR4485991}
for controls acting on the moving set or on the drift.
From the dynamic programming viewpoint, Hamilton--Jacobi equations
with Neumann-type boundary conditions arising from reflected
deterministic control in fixed domains were studied in
\cite{MR816386}. For time-dependent sweeping sets, an
infinite-horizon Hamilton--Jacobi--Bellman (HJB) approach was
developed in \cite{MR4788729}, including
regularity and characterization results for the value function.
In the stochastic case with a fixed domain, the connection between
optimal control of reflected diffusions and HJB equations goes back
to \cite{MR709164}; see also \cite{MR2421330} for
control of the reflection direction and
\cite{calixto2026stochastic} for control-dependent, possibly degenerate
diffusions. Other formulations under uncertainty include randomly
perturbed controls with probabilistic terminal constraints
\cite{MR5104276}.

Time-dependent constraints arise naturally when particles or agents
evolve in environments with moving walls or obstacles. The set $C(t)$
then describes the admissible region at time $t$, while normal
reflection models the contact reaction that keeps trajectories inside
this region. Stochastic sweeping processes thus provide a natural
framework for controlling motion under random perturbations and
evolving geometric constraints; see
\cite{MR2039943,MR2812587} for related diffusion and
crowd-motion models.
In applications, these admissible regions are often nonsmooth: corners
arise where walls or obstacles meet, or where several constraints become
active simultaneously. The normal-cone formulation accommodates the
multiple contact directions at such points without requiring a smooth
boundary.
This setting motivates our study of optimal control problems for
stochastic sweeping processes governed by moving, possibly nonsmooth
sets. To the best of our knowledge, this is the first work to develop
a dynamic programming approach for such problems. We consider a
finite-horizon Bolza problem in which the control
acts on both the drift and the diffusion. We prove continuity of its
value function on $\gph C$ and characterize it as the unique continuous
viscosity solution of a fully nonlinear second-order HJB equation
with the prescribed terminal condition and homogeneous Neumann-type
boundary conditions on the moving domain.

A closely related and particularly useful PDE contribution is
\cite{MR3926550}, which establishes comparison, existence, and
uniqueness for fully nonlinear parabolic equations
with oblique derivative boundary conditions on nonsmooth
time-dependent domains, extending the elliptic theory developed in
\cite{MR1082287} to moving domains.
The assumptions include $W^{1,p}$ regularity in time of the distance
to the domain, for some $p>1$, and a prescribed single-valued $\mathcal C^{1,2}$
reflection field. Our framework requires only Hausdorff continuity
in time and treats normal reflection through the full proximal
normal cone, allowing several normal directions at corners.
The boundary condition is consequently expressed through the
normal cone rather than a smooth normal field.
Our results concern homogeneous normal reflection, whereas
\cite{MR3926550} allows oblique reflection and more general boundary
conditions.

Our assumptions on $C$ combine bounded, uniformly prox-regular values,
Hausdorff continuity, and the existence of a smooth function whose directional derivative is uniformly negative along every outward proximal normal: there are $\mu>0$ and
$\Phi\in\mathcal C^{1,2}([0,T]\times\R^d)$ such that
\begin{equation*}
  \langle\nabla_x\Phi(t,x),v\rangle\leq-\mu\|v\|\quad\text{for all }(t,x)\in\gph C \textrm{ and } v\in N^P(C(t);x).
\end{equation*}
A version of this condition was used in \cite{MR745330} for fixed
domains and subsequently adapted to moving sets in \cite{MR2812587}.
We also investigate its scope: it holds for every Hausdorff-continuous
family of nonempty
closed convex sets with nonempty interior, and for certain nonconvex
sets obtained by removing separated smooth moving holes from a
convex moving set. Thus, the condition does not require a smooth
boundary or a unique normal direction.

This geometric condition plays a central role both in the stability
estimates for the controlled process and in the comparison principle.
For comparison, $\Phi$ is used to construct smooth penalizations
whose normal derivatives have strict signs at boundary contact
points. Together with uniform prox-regularity, this allows the PDE
inequalities to be used in the doubling-of-variables argument.
The proof follows the viscosity-solution techniques based on
Ishii's lemma \cite{MR1118699}, in the moving-domain
form used in \cite{MR3926550}. The main difficulty is to make this
argument compatible with both the weak temporal regularity of the
constraint and its set-valued normal cone. Combining this comparison
result with dynamic programming provides the claimed characterization
of the value function.

The paper is organized as follows. Section~\ref{sec2} introduces
the mathematical background. Section~\ref{sec3} states the geometric
assumptions and provides sufficient conditions for their validity.
Section~\ref{sec4} establishes well-posedness of the stochastic
sweeping process and stability estimates for the controlled
dynamics. Section~\ref{sec5} introduces the Bolza problem, proves
continuity of the value function, and shows that it is a viscosity
solution of the associated HJB equation. Section~\ref{sec6}
establishes the comparison principle and the resulting uniqueness
in the class of continuous viscosity solutions. Technical proofs
are collected in the appendices.

\section{Preliminaries}\label{sec2}

    In what follows, $\R^d$, with $d\in\N$, denotes the 
$d$-dimensional Euclidean space endowed with the inner product 
$\langle\cdot,\cdot\rangle$ and the associated norm $\|\cdot\|$. The closed (resp. open) ball centered at $x$ with radius $r>0$ is denoted by $\mathbb{B}_r[x]$ (resp. $\mathbb{B}_r(x)$), and the closed unit ball is denoted by $\mathbb{B}$. For a subset $A\subset\R^d$, we denote the closure, interior and boundary of $A$, respectively, as $\cl A$, $\inte A$, and $\bd A$. We also set $\mathbb{S} = \{x\in\R^d : \|x\| = 1\}$. For a matrix $M\in \mathbb{R}^{d\times d}$, its trace is denoted by $\text{tr}(M)$. Moreover, $\mathcal{S}^{d\times d}$ denotes the space of symmetric $d\times d$ matrices. For $a,b\in \R$, we denote $[\![a,b]\!] := [a,b]\cap \mathbb{Z}$.\\
	For a nonempty set $S\subset \R^d$, the \emph{distance function} to $S$ is $d(x;S):=\inf_{z\in S}\|x-z\|$.     For brevity, we write $d_S(x):=d(x;S)$. 
	Given nonempty sets $A,B\subset \R^d$, the \emph{excess} of $A$ over $B$ is $\displaystyle e(A,B) := \sup\{d(x;B)\,:\,x\in A\}$, and the \emph{Hausdorff distance} between $A$ and $B$ is 
	$d_H(A,B) := \max\{e(A,B),e(B,A)\}$.
	Further properties of the Hausdorff distance can be found in \cite[Sec. 3.16]{MR2378491}. The \emph{projection} of $x$ onto $S\subset \R^d$ is the set  
$$\operatorname{Proj}_{S}(x):=\left\{z\in S : d_{S}(x)=\Vert x-z\Vert\right\}.$$ When the above set is a singleton, we denote its unique element by $\operatorname{proj}_{S}(x)$. The \emph{proximal normal cone} to a closed set $S\subset \R^d$ at $x\in S$ is defined by
	$$
	N^P(S;x):=\{ v\in \R^d : \exists \eta\geq 0, \forall x'\in S, \langle v,x'-x\rangle\leq \eta\|x'-x\|^2 \}.
	$$
	
	\noindent We recall the concept of uniformly prox-regular sets,
    which encompasses closed convex sets as well as the broad class of nonconvex sets with smooth boundaries. We refer to \cite{MR2768810,MR4659163} for surveys on the subject.
	
\begin{definition}
Let $S\subset \R^d$ be nonempty and closed and $\rho\in ]0,+\infty]$. We say that $S$ is \emph{$\rho$-uniformly prox-regular} if, for all $x\in S$ and $\zeta\in N^P(S;x)$, 
		\begin{equation}
			\langle \zeta,x'-x\rangle\leq \frac{\|\zeta\|}{2\rho}\|x'-x\|^2 \textrm{ for all } x'\in S,
		\label{eq:prox_set_inequality}
        \end{equation}
	\end{definition}
	where we use the convention $1/(+\infty) = 0$. The following proposition provides a characterization of uniformly prox-regular sets 
	(see, e.g.,  \cite{MR2768810}). 
	\begin{proposition}\label{prox_reg_prop}
		Let $S\subset \R^d$ be a nonempty closed set and $\rho\in ]0,+\infty]$. The following assertions are equivalent:
		\begin{enumerate}
			\item [(a)] $S$ is $\rho$-uniformly prox-regular.
			\item [(b)] The projection $\proj_S$ is well-defined on $\{x\in \R^d:d(x;S)<\rho\}$.
		\end{enumerate}
	\end{proposition}
\noindent Combining Proposition \ref{prox_reg_prop} with the Bunt--Motzkin theorem
\cite{Bunt1934,Motzkin1935}, one deduces that a nonempty closed set
$S\subset\mathbb{R}^d$ is convex if and only if it is
$\infty$-uniformly prox-regular.

\noindent The space of continuous functions from $[0,T]$ to $\R^d$ is denoted by $\mathcal{C}([0,T];\R^d)$. We endow this space with the supremum norm, i.e., $\|f\|_\infty = \sup\{\|f(t)\|\,:\,t\in[0,T]\}$ for all $f\in \mathcal{C}([0,T];\R^d)$. We denote by $\mathcal{C}^{1,2}([0,T]\times \R^d)$ the space of continuous functions  $\phi\colon [0,T]\times \R^d\to \R$ such that $\partial_t\phi$, $\nabla_x \phi$ and $D_x^2\phi$ exist and are continuous on $[0,T]\times \R^d$.\\
The variation of a given function $f\colon [a,b]\to \R^d$ on $[a',b']\subset [a,b]$ corresponds to
    \begin{equation*}
    \var(f;[a',b']) := \sup\left\{ \sum_{i=0}^{n-1}\|f(t_{i+1}^n)-f(t_i^n)\| : n\in \N , a'=t_0^n\leq \cdots\leq t_n^n = b'  \right\}.
\end{equation*}
When $\var(f;[a,b])<\infty$, we say that $f$ has bounded variation.\\

Suppose that $f\colon [a,b]\to \R^d$ is a continuous function with bounded variation, then $df$ denotes its vector-valued differential measure and $|df|$ its total variation measure. The latter coincides with the Lebesgue-Stieltjes measure induced by the function $t\mapsto \var(f;[a,t])$ (see, e.g., \cite[chap. III, sec. \S 17]{MR206190}). It is clear that $df\ll|df|$. Moreover, $\frac{df}{|df|}$ denotes the Radon-Nikodym derivative of $df$ with respect to $|df|$. It is known that $|df|$-a.e., $\frac{df}{|df|}\in \mathbb{S}$ (see, e.g., \cite[Theorem 3.5, p. 202]{MR1216137}). For a continuous function $\phi\colon [a,b]\to \R^d$, we  have 
\begin{equation*}
    \forall r,r'\in [a,b] :  \int_r^{r'} \langle \phi(t),df(t)\rangle = \int_{r}^{r'} \left\langle \phi(t),\frac{df}{|df|}(t) \right\rangle d|df|(t).
\end{equation*}
By a slight abuse of notation, we often write $\int_r^{r'} a(t) |df(t)|$ or $\int_r^{r'} a(t) |df_t|$ instead of $\int_r^{r'} a(t) d|df|(t)$.

The graph of a set-valued mapping $C\colon [0,T]\tto \R^d$ is defined by
\begin{equation*}
    \gph C := \{(t,x)\in [0,T]\times \R^d : x\in C(t)\}.  
\end{equation*}

	\begin{definition}
		A set-valued mapping $C\colon [0,T]\tto \R^d$ with nonempty closed values is said to be Hausdorff-continuous if, for every $\epsilon >0$, there exists $\delta>0$ such that 
        $
        d_H(C(s),C(t))<\epsilon$ for all $s,t\in [0,T]$  with $ |t-s|<\delta$.
	\end{definition}
	For a set-valued mapping $C\colon [0,T]\tto \R^d$, define its modulus of continuity  by
    \begin{equation}\label{mod-cont-def}
        \mathsf{M}_C(r) := \sup\{ d_H(C(t),C(s)): t,s\in [0,T], |t-s|\leq r\}  \text{, for all }r\geq 0.
    \end{equation}
    If $C\colon [0,T]\tto \R^d$ is Hausdorff-continuous, then $\displaystyle\lim_{r\searrow 0} \mathsf{M}_C(r) = 0$ and the map $r\mapsto\mathsf{M}_C(r)$ is nondecreasing.

Throughout, we work on a filtered probability space
$(\Omega,\mathcal{F},(\mathcal{F}_t)_{t\in[0,T]},\mathbb{P})$
satisfying the usual conditions. For background on continuous
semimartingales, stochastic integration, and It\^o's formula, see, e.g., 
\cite[Chap.~II]{MR2273672} and \cite[Chap.~IV]{MR1725357}.
For real-valued continuous semimartingales $X$ and $Y$, we write $[X,Y]$
for their \emph{quadratic covariation} and $[X]:=[X,X]$ for the
\emph{quadratic variation} of $X$.
Let $B$ be an $\ell$-dimensional Brownian motion with respect to
$(\mathcal{F}_t)$ and let $H$ be an $\R^\ell$-valued progressively
measurable process such that $\int_0^T\|H_s\|^2\,ds<\infty$ almost surely.
Then $M_t:=\int_0^t \langle H_s, dB_s\rangle$ is a continuous local martingale with
$[M]_t=\int_0^t\|H_s\|^2\,ds$. Moreover, for every $p>0$ and every $[0,T]$-valued
stopping time $\tau$, the Burkholder--Davis--Gundy (BDG) inequalities give
\begin{equation}
  c_p\,\mathbb{E}\!\left[\left(\int_0^\tau \|H_s\|^2\,ds\right)^{p/2}\right]
  \le \mathbb{E}\!\left[\sup_{0\le t\le\tau}|M_t|^p\right]
  \le c_p'\,\mathbb{E}\!\left[\left(\int_0^\tau \|H_s\|^2\,ds\right)^{p/2}\right],
\label{eq:bdg}
\end{equation}
where the constants $0<c_p\le c_p'<\infty$ depend only on $p$.

    \section{Standing Assumptions}\label{sec3}

    The following list of assumptions will be taken into account throughout the paper.
    \begin{enumerate}[label=$(\textbf{H}_{\arabic*})$]
		\item \label{proxreg-stand-cond}  There exists $\rho>0$ such that for all $t\in [0,T]$, $C(t)$ is nonempty, bounded, closed and $\rho$-uniformly prox-regular.
        
		\item \label{hausd-stand-cond} The set-valued map $C$ is Hausdorff-continuous.
		\item \label{regular-stand-cond} There is $\mu>0$ and $\Phi\in \mathcal{C}^{1,2}([0,T]\times \R^d)$ such that for all $(t,x)\in \gph C$ and for all $v\in N^P(C(t);x)$ one has
		\begin{equation}\label{regularity111}
			\langle \nabla_x \Phi(t,x),v\rangle\leq -\mu\|v\|.
		\end{equation}
    \end{enumerate}

    \begin{remark}\label{bounded-coefficients}
        Assumptions \ref{proxreg-stand-cond}--\ref{regular-stand-cond} imply that $\gph C$ is compact. Moreover, the function $\Phi$ provided by \ref{regular-stand-cond} satisfies
    \begin{equation}
        \sup_{(t,x)\in \gph C}(|\Phi(t,x)| + \|\partial_t\Phi(t,x)\| + \|\nabla_x \Phi(t,x)\| + \|D_x^2\Phi(t,x)\|)<\infty.
    \label{eq:bounds_Psi}
    \end{equation} 
         Assumption \ref{regular-stand-cond} was introduced (to the best of our knowledge) in \cite[p. 522]{MR745330} for a fixed set (i.e. $C$ independent of time). Later, in \cite[Definition 3.3]{MR2812587}, the authors extended the property for moving sets. 
    \end{remark}
    
    In the following, we will prove that under convexity the condition \ref{regular-stand-cond} holds. First, we need the following result. We refer to  Appendix \ref{proof-smooth-center-lemma} for a proof.
    \begin{lemma}\label{smooth-center-lemma}
    Assume that $C\colon [0,T]\tto \R^d$ has  nonempty, closed and convex values and that  \ref{hausd-stand-cond} holds. If $\inte C(t)\neq \emptyset$ for all $t\in [0,T]$, there exist a function $\phi\in\mathcal{C}^\infty([0,T];\R^d)$ and $r>0$ such that $\B_r(\phi(t))\subset C(t)$ for all $t\in [0,T]$.
\end{lemma}
\begin{proposition}\label{thm-convex-H4}
Assume that $C\colon [0,T]\tto \R^d$ has  nonempty, closed and convex values and that \ref{hausd-stand-cond} holds. Suppose that $\inte C(t)\neq \emptyset$ for all $t\in [0,T]$. Then, \ref{regular-stand-cond} holds. Moreover, the associated function $\Phi$ belongs to $\mathcal{C}^\infty([0,T]\times\R^d)$.
\end{proposition}
\begin{proof}
    By using Lemma \ref{smooth-center-lemma}, there is a function $\phi\in \mathcal{C}^\infty([0,T];\R^d)$ and $r>0$ such that $\mathbb{B}_r(\phi(t))\subset C(t), \forall t\in [0,T]$.
    We take $\Phi(t,x) := -\frac{1}{2}\|x-\phi(t)\|^2$ and observe that $\Phi\in \mathcal{C}^{\infty}([0,T]\times \R^d)$. Consider $(t,x)\in \gph C$ and take any $v\in N^P(C(t);x)$. Since $\mathbb{B}_r(\phi(t))\subset C(t)$, by the convexity of $C(t)$, we get 
    \begin{equation*}
        \langle v,(\phi(t)+rb)-x\rangle\leq 0 \quad \textrm{ for all } b\in \mathbb{B}.
    \end{equation*}
    Hence, $\langle v,\phi(t)-x\rangle\leq -r\|v\|$. Therefore, \eqref{regularity111} holds with $\Phi$ and $\mu=r$.
\end{proof}
In the next proposition, we show that both moving sublevel sets of smooth functions and convex moving sets with ``smooth" moving holes satisfy condition \ref{regular-stand-cond} (see Figure \ref{fig-smooth-holes}). See Appendix \ref{app-proof-convex-holes} for the proof.
\begin{proposition}\label{convex-holes-H4}
The following assertions hold.
    \begin{enumerate}[label = (\alph*)]
        \item Let us consider a function $g\in\mathcal{C}^{1,2}([0,T]\times \R^d)$ and for $t\in [0,T]$, the sublevel set $D(t):= \{x\in \R^d : g(t,x)\leq 0\}$. Assume that 
    \begin{equation*}
        \bd D(t)\subset \{x\in \R^d : \nabla_x g(t,x)\neq 0\},
    \end{equation*}
    and $
        \eta:=\inf\{\|\nabla_x g(t,x)\| : t\in [0,T], x\in \bd D(t)\}>0$.
    Then, \ref{regular-stand-cond} holds for the moving set $D$ with $\mu = \eta$ and $\Phi = -g$.

    \item Let $C\colon [0,T]\tto \R^d$ be a set-valued mapping whose values are closed, bounded, convex with nonempty interior, and \ref{hausd-stand-cond} holds. Consider the set of functions $\{g_i\colon [0,T]\times \R^d\to \R | i\in [\![1,m]\!] \}$ such that $g_i\in \mathcal{C}^{1,2}([0,T]\times \R^d)$. Set $D_i\colon [0,T]\tto \R^d$ defined by $D_i(t) = \{x\in \R^d : g_i(t,x)\geq  0\}$ and suppose that 
    \begin{enumerate}[label = \roman*)]
        \item For all $i\in [\![1,m]\!]$ and $t\in [0,T]$, $\{ x\in \R^d:g_i(t,x)<0 \}\subset C(t)$.
        \item The sets $\{ x\in \R^d:g_i(t,x)\leq 0 \}_{i=1}^m$ are pairwise disjoint for all $t\in [0,T]$.
        \item For all $t\in [0,T]$, $i\in [\![1,m]\!]$, $\bd D_i(t)\cap \bd C(t) = \emptyset$. 
        \item For all $t\in [0,T]$ and $i\in[\![1,m]\!]$, $\bd D_i(t)\subset \{x\in \R^d : \nabla_x g_i(t,x)\neq 0\}$.
    \item For all $i\in [\![1,m]\!]$, 
        $\eta_i:=\inf\{\|\nabla_x g_i(t,x)\|:t\in [0,T],x\in \bd D_i(t)\}>0$.
    \end{enumerate}
    Then, $t\tto C(t)\cap \bigcap_{i=1}^m D_i(t)$ satisfies \ref{regular-stand-cond}.
    \end{enumerate}
\end{proposition}
\begin{figure}[htbp]
     \centering
     \includegraphics[width=0.4\textwidth]{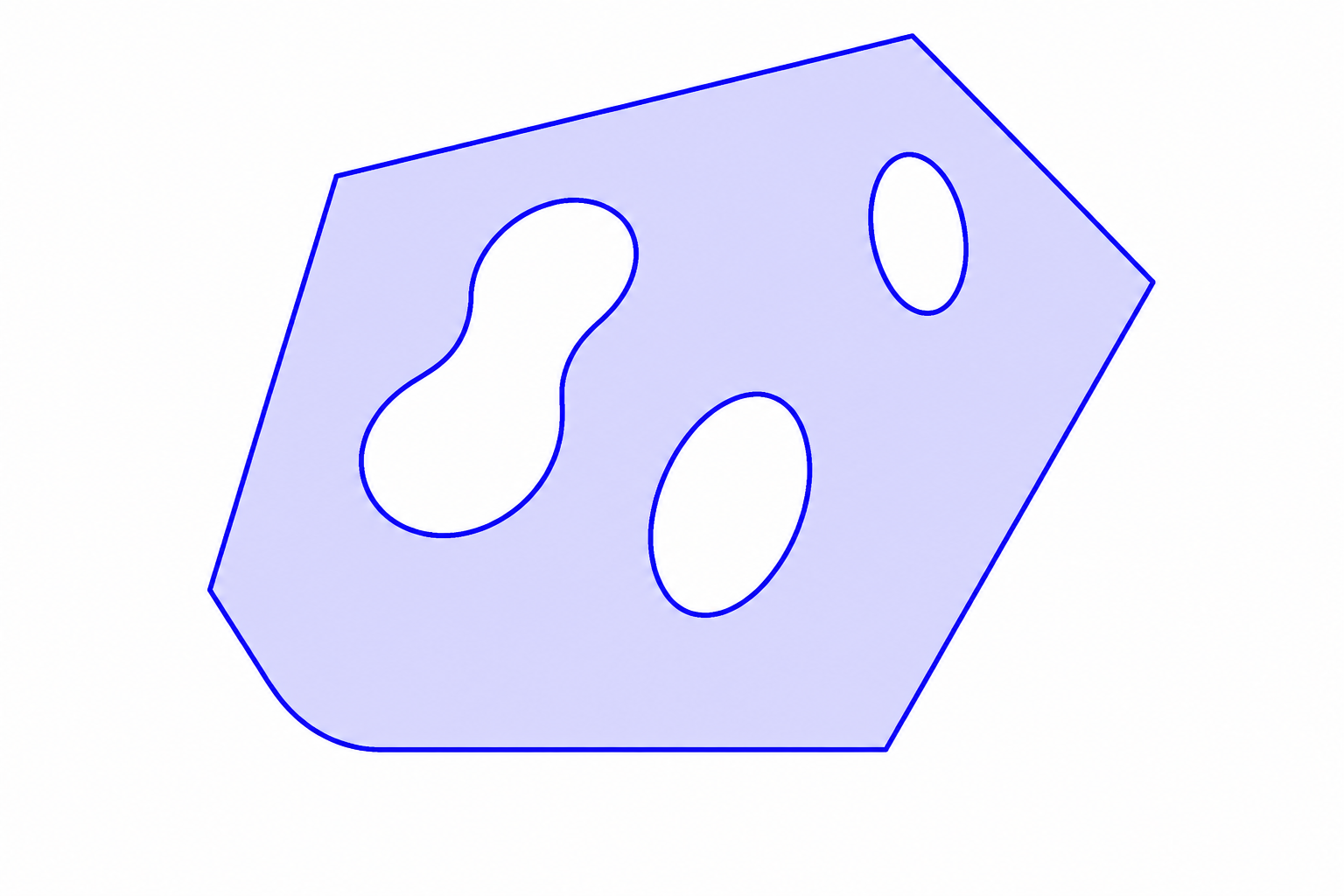}
     \caption{A nonconvex and nonsmooth set satisfying \ref{regular-stand-cond}, as shown in Proposition \ref{convex-holes-H4}(b).}
     \label{fig-smooth-holes}
 \end{figure}

    \section{Stochastic Sweeping Process}\label{sec4}

Let $(B_t)$ be a $\ell$-dimensional Brownian motion with respect to $(\mathcal{F}_t)$. Let the functions $$b\colon \Omega\times[0,T]\times \R^d \to \R^d\text{ and }\sigma\colon \Omega\times [0,T]\times \R^d \to \R^{d\times \ell},$$ where for fixed $\omega$, we assume that $b(\omega,\cdot,\cdot)$, $\sigma(\omega,\cdot,\cdot)$ are Carathéodory mappings\footnote{$\phi\colon [0,T]\times \R^d\to \R^d$ is a Carathéodory mapping if for all $(t,x)\in [0,T]\times \R^d$, $\phi(\cdot,x)$ is Borel-measurable and $\phi(t,\cdot)$ is continuous.} on $[0,T]\times \R^d$ and for fixed $x\in \R^d$, the mappings $(\omega,t)\mapsto b(\omega,t,x)$ and $(\omega,t)\mapsto \sigma(\omega,t,x)$ are progressively measurable processes with respect to $(\mathcal{F}_t)$. Moreover, they satisfy, for all $t\in [0,T]$ and  $ x,y\in C(t)$
\begin{equation*}
    \|b(t,x)-b(t,y)\|_\infty\leq L_b\|x-y\| \text{ and } \|\sigma(t,x)-\sigma(t,y)\|_\infty\leq L_\sigma\|x-y\|,
\end{equation*}
and $\max\{ \|b(t,x)\|_\infty,\|\sigma(t,x)\|_\infty\}\leq M$ for all $(t,x)\in \gph C$. Here,  $L_b, L_\sigma, M$ are fixed positive constants.\\
Let $C\colon [0,T]\tto \R^d$ be a moving set and $\xi$ a $\mathcal{F}_0$-measurable random variable with $\mathbb{P}(\xi\in C(0)) = 1$. The stochastic sweeping process is described by the differential inclusion
\begin{equation}\label{eqn-sweep-sto1}
    dX_t \in -N^P(C(t);X_t) + b(t,X_t)dt + \sigma(t,X_t)dB_t , X_0 = \xi\in C(0).
\end{equation}
 This differential inclusion is also referred to as the Skorokhod problem with normal reflection on the boundary of the moving set $C$ (see, e.g., \cite[Sec. 6]{sto-sweep-proc2026}). A solution of \eqref{eqn-sweep-sto1} is defined as follows.  We say that a pair of continuous processes $(X,K)$ is a \emph{strong solution} of \eqref{eqn-sweep-sto1} if $(X_t)$ is adapted  to $(\mathcal{F}_t)_{t\in [0,T]}$, $X_t\in C(t)$ for all $t\in[0,T]$ almost surely, and
\begin{equation*}
X_t = K_t + \int_{0}^{t} b(s,X_s)ds + \int_{0}^{t} \sigma(s,X_s)d B_s, \forall t\in [0,T], \mathbb{P}\text{-a.e.}
\end{equation*}
and $K$ is a continuous process with bounded variation such that 
$$
\frac{dK_t}{|dK_t|}\in -N^P(C(t);X_t), \;\; |dK|\text{-a.e.}, \;\; K_{0} = \xi. 
$$ 

The next theorem establishes existence and uniqueness of solutions to
\eqref{eqn-sweep-sto1}. It extends \cite[Theorem 3.1]{MR745330}, where
the constraint set is time-independent, and
\cite[Theorem 3.9]{MR2812587}, where the moving set is Lipschitz
continuous in time. Here, we retain the same spatial assumptions on
each set $C(t)$ as in \cite{MR2812587}, while requiring only continuity
with respect to time. We also allow the drift and diffusion coefficients
to be random. The proof adapts the arguments of these works and is
provided in Appendix~\ref{appendix-proof-main-exist-thm}.
\begin{theorem}\label{main-thm-exist-uniqueness}
		  Suppose that \ref{proxreg-stand-cond}--\ref{regular-stand-cond} hold. Then, there exists a unique strong solution to stochastic sweeping process \eqref{eqn-sweep-sto1}.
	\end{theorem}

\subsection{Stability Analysis}
In this subsection, we want to study some stability estimates for the solution of \eqref{eqn-sweep-sto1}. These results will be helpful in the subsequent sections. From now on, we consider 
$$b\colon [0,T]\times \R^d\times \R^k\to \R^d\text{ and }\sigma\colon [0,T]\times \R^d\times \R^k\to \R^{d\times \ell}$$
 and a nonempty compact set $U\subset \R^k$. Suppose that $b,\sigma$ are continuous functions on $[0,T]\times \R^d\times U$ and for all $a\in U$, $t\in [0,T]$ and $x,y\in C(t)$
 \begin{equation*}
     \|b(t,x,a)-b(t,y,a)\|\leq L_b\|x-y\| \text{ and } \|\sigma(t,x,a)-\sigma(t,y,a)\|_{\text{HS}}\leq L_\sigma\|x-y\| 
 \end{equation*}
 where $L_b$ and $L_\sigma$ are positive constants and $\|\cdot \|_{\text{HS}}$ denotes the Hilbert-Schmidt norm.
 \begin{remark}
     Since $b,\sigma$ are continuous and $\gph C\times U$ is compact, there is $M>0$ such that for all $(t,x)\in \gph C$ and $a\in U$ 
 \begin{equation}\label{boundedness-b-sigma}
      \|b(t,x,a)\| \leq M \quad \textrm{ and } \quad  \|\sigma(t,x,a) \|_{\text{HS}} \leq M.
 \end{equation}
 \end{remark}
  Define
$$\mathcal{U} := \{\alpha\colon \Omega\times [0,T]\to U :\ \alpha \text{ is progressively  measurable with respect to }(\mathcal{F}_t)_{t\in [0,T]}\}.$$
For a given $t\in [0,T]$, a $\mathcal{F}_t$-measurable random variable $\xi\in C(t)$ and a control $\alpha\in \mathcal{U}$, we define $(X^{t,\xi,\alpha},K^{t,\xi,\alpha})$ as the pair of processes $X_s^{t,\xi,\alpha}\in C(s)$ for all $s\in[t,T]$ almost surely satisfying
\begin{equation}\label{eqn-t,xi,alpha}
X_s^{t,\xi,\alpha} = K_s^{t,\xi,\alpha} + \int_{t}^{s} b(\tau,X_\tau^{t,\xi,\alpha},\alpha_\tau)d\tau + \int_{t}^{s} \sigma(\tau,X_\tau^{t,\xi,\alpha},\alpha_\tau)d B_\tau, \forall s\in [t,T].
\end{equation}
and  $K^{t,\xi,\alpha}$ is a continuous process with bounded variation such that 
\begin{equation}
\frac{dK_s^{t,\xi,\alpha}}{|dK_s^{t,\xi,\alpha}|}\in -N^P(C(s);X_s^{t,\xi,\alpha}) \;\; |dK^{t,\xi,\alpha}|\text{-a.e.},\;\; K_{t}^{t,\xi,\alpha} = \xi.
\label{eq:dK_in_normal_cone}
\end{equation}
The existence of such pair is guaranteed by Theorem \ref{main-thm-exist-uniqueness} under \ref{proxreg-stand-cond}--\ref{regular-stand-cond}.

Recall that $\rho>0$ and $\mu>0$ are defined in~\ref{proxreg-stand-cond} and~\ref{regular-stand-cond}, respectively, and the modulus of continuity $\mathsf{M}_C$ is defined in~\eqref{mod-cont-def}. 

\begin{lemma}
\label{lem-sweep-increment}
Assume that \ref{proxreg-stand-cond}--\ref{regular-stand-cond} hold.
For every $p\geq1$ there exists $c_p>0$ such that, for every
$(t,x)\in\operatorname{gph} C$, $\alpha\in\mathcal U$ and $s\in[t,T]$
with $\mathsf M_C(s-t)<\rho$,
\begin{equation}\label{eq-sweep-increment}
 \mathbb E\!\left(\|X_s^{t,x,\alpha}-x\|^p\right) \leq c_p\bigl((s-t)^{p/2}+\mathsf M_C(s-t)^{p/2}\bigr).
\end{equation}
\end{lemma}

\begin{proof}
We first prove the estimate for
$p\geq2$; the case $1\leq p<2$ will follow from Hölder's inequality. Fix $(t,x)\in\operatorname{gph}C$, $\alpha\in\mathcal U$ and $s\in[t,T]$ with $\delta:=\mathsf M_C(s-t)<\rho$. The case $s=t$ being immediate, we assume that $s>t$. Write $(X,K):=(X^{t,x,\alpha},K^{t,x,\alpha})$, $\beta:=\mu\rho$ and set
$$
 F(r,y):=\exp\!\left(-\frac{2\Phi(r,y)}{\beta}\right)\bigl(\|y-x\|^2+2\rho\delta\bigr) \quad\text{for } t\leq r\leq s.
$$
For $y\in C(r)$, $n\in-N^P(C(r);y)$, and $z\in C(r)$, inequality~\eqref{eq:prox_set_inequality} and \ref{regular-stand-cond} give
\begin{equation}\label{eq-stab-inward}
 \langle y-z,n\rangle\leq\frac{\|n\|}{2\rho}\|y-z\|^2\quad\text{and}\quad\langle\nabla_x\Phi(r,y),n\rangle\geq\mu\|n\| .
\end{equation}
Since $x\in C(t)$, $d(x,C(r))\leq\delta<\rho$. Thus, the
projection $z$ of $x$ onto $C(r)$ is well-defined and satisfies $\|z-x\|\leq\delta$. Therefore, we have
$$
 \langle y-x,n\rangle
 \leq\|n\|\left(\frac{\|y-z\|^2}{2\rho}+\delta\right)
 \leq\frac{\|n\|}{\rho}\bigl(\|y-x\|^2+\delta^2+\rho\delta\bigr)
 \leq\frac{\|n\|}{\rho}\bigl(\|y-x\|^2+2\rho\delta\bigr).
$$
In turn, since $\beta=\mu\rho$ and
$\nabla_y F=2e^{-2\Phi/\beta}(y-x)-(2/\beta)F\nabla_x\Phi$, the second inequality in~\eqref{eq-stab-inward} implies that $\langle\nabla_y F(r,y),n\rangle\leq 0$.

By Remark~\ref{bounded-coefficients} and \eqref{boundedness-b-sigma},
there is a uniform constant $c>0$ such that on the graph of $C$,
$$
 \mathcal L^\alpha F:=\partial_rF+\langle b,\nabla_yF\rangle
       +\tfrac12\operatorname{tr}(\sigma^\top D_y^2F\,\sigma)\leq c,
 \qquad \|\sigma^\top\nabla_y F\|^2\leq c F ,
$$
where $b,\sigma$ are evaluated at $(r,y,\alpha_r)$. For the first bound,
$F$ and its derivatives in the displayed formula are uniformly bounded.
For the second bound, the formula for $\nabla_yF$ gives
$\|\sigma^\top\nabla_yF\|^2\leq c(\|y-x\|^2+F^2)\leq c F$,
using $\|y-x\|^2\leq c F$ and boundedness of $F$.

Set $q:=p/2$, choose $a:=\frac{c(q+1)}{2}$ and define
$G(r,y):=F(r,y)+a(s-r)$. For $r<s$, $G\geq a(s-r)>0$ and $G\geq F$.
Applying It\^o's formula to $G(r,X_r)^q$ gives 
\[
 \begin{aligned}
 d\bigl(G(r,X_r)^q\bigr)
 ={}&qG^{q-1}\left[\mathcal L^\alpha F-a+
               \frac{q-1}{2G}\|\sigma^\top\nabla_yF\|^2\right]dr\\
   &+qG^{q-1}\langle\sigma^\top\nabla_yF,dB_r\rangle
    +qG^{q-1}\langle\nabla_yF,dK_r\rangle ,
 \end{aligned}
\]
where the functions are evaluated along $X$. The coefficient of $dr$
is nonpositive by the choice of $a$ and the bound
$\|\sigma^\top\nabla_yF\|^2/G\leq c$. The last term is nonpositive by
the sign of $\langle\nabla_yF,n\rangle$ and the inward reflection
condition on $dK$. Moreover, the stochastic
integral has zero expectation since its integrand is bounded there.
Taking expectations, it gives
\[
 \mathbb E[F(s,X_s)^q]\leq G(t,x)^q
 \leq c_p\bigl(\delta+s-t\bigr)^q
 \leq c_p\bigl(\delta^q+(s-t)^q\bigr).
\]
As $\|X_s-x\|^2\leq c F(s,X_s)$, this proves
\eqref{eq-sweep-increment} for $p\geq 2$. \\
Finally, consider $p\in [1,2[$. By Hölder's inequality and the result just established, we have
\begin{equation*}
    \begin{aligned}
    \mathbb{E}(\|X_s^{t,x,\alpha}-x\|^p)\leq \mathbb{E}(\|X_s^{t,x,\alpha}-x\|^2)^{p/2}&\leq c_2^{p/2}\bigl((s-t)+\mathsf M_C(s-t)\bigr)^{p/2}\\
    &\leq (2c_2)^{p/2}[(s-t)^{p/2} + \mathsf{M}_C(s-t)^{p/2}]
    \end{aligned}
\end{equation*}
and we conclude the desired.
\end{proof} 
In the next proposition, we show a continuity result for the process $X^{t,x,\alpha}$ with respect to $(t,x)\in \gph C$, uniformly on $\alpha\in \mathcal{U}$. 

\begin{proposition}[Stability with respect to the initial data]\label{cont-sol-sweep-sto}
Assume that \ref{proxreg-stand-cond}--\ref{regular-stand-cond} hold.
For every $p\geq1$ there exists $\mathscr K_p>0$ such that, for all
$(t,x),(t',x')\in\operatorname{gph} C$ with
$\mathsf M_C(|t-t'|)<\rho$ and all $\alpha\in\mathcal U$, setting
$\bar t=\max\{t,t'\}$, we have
\begin{equation}\label{eq-cont-sol-sweep-improved}
 \mathbb E\!\left[\sup_{r\in[\bar t,T]}
   \|X_r^{t,x,\alpha}-X_r^{t',x',\alpha}\|^p\right]
 \leq\mathscr K_p\bigl(\|x-x'\|^p+|t-t'|^{p/2}
                     +\mathsf M_C(|t-t'|)^{p/2}\bigr).
\end{equation}
\end{proposition}

\begin{proof}
Assume by symmetry that $t\leq t'$. We first prove the estimate for
$p\geq2$; the case $1\leq p<2$ will follow from Hölder's inequality.
Write $(X,K)$ and $(X',K')$ for the two solutions, driven by the same
Brownian motion and control. Constants $c,c_p>0$ may change from line
to line and depend only on the standing data and, for $c_p$, on $p$.
On $[t',T]$, set $\beta:=\mu\rho$ and
\[
 V_r:=X_r-X'_r,\qquad
 w_r:=e^{-(\Phi(r,X_r)+\Phi(r,X'_r))/\beta},\qquad
 A_r:=w_r\|V_r\|^2.
\]
Since $\Phi$ is bounded on the graph of $C$, $w$ is bounded above and
away from zero, uniformly in the initial data and the control.

Write $b_r:=b(r,X_r,\alpha_r)$, $\sigma_r:=\sigma(r,X_r,\alpha_r)$ and
$g_r:=\nabla_x\Phi(r,X_r)$, and use primes for evaluation at $X'_r$.
Set $\Delta b_r:=b_r-b'_r$, $\Delta\sigma_r:=\sigma_r-\sigma'_r$ and
\[
 L_r:=\mathcal L^\alpha\Phi(r,X_r)+\mathcal L^\alpha\Phi(r,X'_r),
 \qquad \xi_r:=\sigma_r^\top g_r+(\sigma'_r)^\top g'_r.
\]
It\^o's formula and the product rule give
$dA_r=D_r\,dr+\langle H_r,dB_r\rangle+dR_r$, where
\[
 \begin{aligned}
 \frac{D_r}{w_r}
 &=2\langle V_r,\Delta b_r\rangle+\|\Delta\sigma_r\|_{\mathrm{HS}}^2
   +\|V_r\|^2\left(-\frac{L_r}{\beta}
                         +\frac{\|\xi_r\|^2}{2\beta^2}\right)
   -\frac{2}{\beta}\langle\xi_r,(\Delta\sigma_r)^\top V_r\rangle,\\
 H_r&=w_r\left(2(\Delta\sigma_r)^\top V_r
                              -\frac{\|V_r\|^2}{\beta}\xi_r\right),\\
 dR_r&=w_r\left(2\langle V_r,dK_r-dK'_r\rangle
       -\frac{\|V_r\|^2}{\beta}
          \bigl(\langle g_r,dK_r\rangle+\langle g'_r,dK'_r\rangle\bigr)\right).
 \end{aligned}
\]
The last term in $D_r$ comes from the quadratic covariation of $w$
and $\|V\|^2$.
Taking each solution as the comparison point for the other in
\eqref{eq-stab-inward}, we obtain
\[
 \begin{aligned}
 2\langle V_r,dK_r-dK'_r\rangle
 &\leq\frac{\|V_r\|^2}{\rho}(|dK_r|+|dK'_r|),\\
 \langle g_r,dK_r\rangle+\langle g'_r,dK'_r\rangle
 &\geq\mu(|dK_r|+|dK'_r|).
 \end{aligned}
\]
Thus $dR_r\leq A_r(1/\rho-\mu/\beta)(|dK_r|+|dK'_r|)=0$.
Moreover, $L_r$ and $\xi_r$ are uniformly bounded, while
$\|\Delta b_r\|+\|\Delta\sigma_r\|_{\mathrm{HS}}\leq c\|V_r\|$ and
$\|(\Delta\sigma_r)^\top V_r\|\leq c\|V_r\|^2$.
Consequently, $|D_r|+\|H_r\|\leq c A_r$, and hence
\[
 dA_r\leq c A_r\,dr+\langle H_r,dB_r\rangle,
 \qquad \|H_r\|\leq c A_r.
\]

We now estimate the supremum directly. Set $q:=p/2\geq1$ and
$A^*(u):=\sup_{t'\leq r\leq u}A_r$.
Integrating the preceding inequality, taking the supremum, raising
to the power $q$, and using H\"older's inequality, we get
\[
 \mathbb E[A^*(u)^q]
 \leq c_p\mathbb E[A_{t'}^q]
      +c_p\int_{t'}^u\mathbb E[A^*(r)^q],dr
      +c_p\mathbb E\!\left[\sup_{t'\leq v\leq u}
          \left|\int_{t'}^v\langle H_r,dB_r\rangle\right|^q\right].
\]
Since $\int_{t'}^u\|H_r\|^2dr\leq c A^*(u)\int_{t'}^u A_r\,dr$,
the Burkholder--Davis--Gundy and Young inequalities yield
\[
 \begin{aligned}
 c_p\mathbb E\!\left[\sup_{t'\leq v\leq u}
          \left|\int_{t'}^v\langle H_r,dB_r\rangle\right|^q\right]
 &\leq c_p\mathbb E\!\left[
         A^*(u)^{q/2}\left(\int_{t'}^u A_r\,dr\right)^{q/2}\right]\\
 &\leq\tfrac12\mathbb E[A^*(u)^q]
           +c_p\mathbb E\!\left[\left(\int_{t'}^u A_r\,dr\right)^q\right]\\
 &\leq\tfrac12\mathbb E[A^*(u)^q]
           +c_p\int_{t'}^u\mathbb E[A^*(r)^q],dr.
 \end{aligned}
\]
The last inequality uses
$(\int_{t'}^u A_r\,dr)^q\leq(u-t')^{q-1}\int_{t'}^u A_r^q\,dr$.
All terms are integrable by boundedness of the state space and the
coefficients. Absorbing the term $\tfrac12\mathbb E[A^*(u)^q]$ and
applying Gr\"onwall's lemma gives
$\mathbb E[A^*(T)^q]\leq c_p\mathbb E[A_{t'}^q]$.
Since $w$ is bounded above and away from zero and $X'_{t'}=x'$, this yields
\begin{equation}\label{eqn-V1}
 \mathbb E\!\left[\sup_{t'\leq r\leq T}\|X_r-X'_r\|^p\right]
 \leq c_p\,\mathbb E\bigl[\|X_{t'}-x'\|^p\bigr],\qquad p\geq2.
\end{equation}
Inserting $x$ and applying Lemma~\ref{lem-sweep-increment}, we obtain
\[
 \begin{aligned}
 \mathbb E\|X_{t'}-x'\|^p
 &\leq2^{p-1}\bigl(\mathbb E\|X_{t'}-x\|^p+\|x-x'\|^p\bigr)\\
 &\leq c_p\bigl(\|x-x'\|^p+(t'-t)^{p/2}
                              +\mathsf M_C(t'-t)^{p/2}\bigr).
 \end{aligned}
\]
Together with \eqref{eqn-V1}, this proves the proposition for $p\geq2$.
Finally, for $1\leq p<2$, Jensen's inequality and the result for $p=2$
give
\[
 \begin{aligned}
 \mathbb E\!\left[\sup_{t'\leq r\leq T}\|X_r-X'_r\|^p\right]
 &\leq\left(\mathbb E\!\left[
           \sup_{t'\leq r\leq T}\|X_r-X'_r\|^2\right]\right)^{p/2}\\
 &\leq c_p\bigl(\|x-x'\|^2+(t'-t)+\mathsf M_C(t'-t)\bigr)^{p/2}\\
 &\leq c_p\bigl(\|x-x'\|^p+(t'-t)^{p/2}
                         +\mathsf M_C(t'-t)^{p/2}\bigr).
 \end{aligned}
\]
This proves \eqref{eq-cont-sol-sweep-improved} for every $p\geq1$.
\end{proof}

\section{Stochastic Optimal Control Problem}\label{sec5}
The optimal control problem that we are interested to study can be formulated in the following way: Given $(t,x)\in \gph C$ and $\alpha\in \mathcal{U}$, we define the cost functional
\begin{equation*}
    J(t,x;\alpha) := \mathbb{E}\left(
    \int_t^T \ell(s,X_s^{t,x,\alpha},\alpha_s)\,ds
    + g(X_T^{t,x,\alpha})
    \right),
\end{equation*}
where $X^{t,x,\alpha}$ is defined as in \eqref{eqn-t,xi,alpha}, and the value function
\begin{equation}\label{value-function}
    \mathsf{v}(t,x) = \inf_{\alpha\in \mathcal{U}} J(t,x;\alpha).
\end{equation}
We assume that $\ell$ and $g$ are continuous functions and
\begin{equation*}
   \forall a\in U, t\in [0,T], x,y\in C(t) :  |\ell(t,x,a)-\ell(t,y,a)|\leq L_\ell\|x-y\|,
\end{equation*}
and $|g(x)-g(y)|\leq L_g\|x-y\|,\forall x,y\in C(T)$, where $L_\ell$ and $L_g$ are positive constants. 
A direct consequence of Proposition~\ref{cont-sol-sweep-sto} and of the Lipschitz
continuity of $\ell$ and $g$ is the continuity of the value function $\mathsf{v}$
on $\operatorname{gph}C$. The proof is rather standard and follows the usual argument
(see, e.g., \cite[Proposition 3.1, p. 178]{MR1696772}).

\begin{proposition}\label{v-continuous}
    For all $(t,x)\in \gph C$
        \begin{equation}\label{prop-limit-J}
            \lim_{\substack{(t',x')\to (t,x)\\ (t',x')\in \gph C}}\sup_{\alpha\in \mathcal{U}}|J(t',x';\alpha)-J(t,x;\alpha)| = 0.
        \end{equation}
Consequently, the value function $\mathsf{v}\colon \gph C\to \R$ is continuous.
\end{proposition}

A key tool for the analysis of the value function $\mathsf{v}$ is the so-called dynamic programming principle. 
\begin{proposition}\label{DPP}
    For $(t,x)\in \gph C$ and a family of stopping times $\{\theta^\alpha : \alpha\in \mathcal{U}\}$ defined on $[t,T]$, we have that the value function $v$ satisfies 
\begin{equation*}
    \begin{aligned}
    \mathsf{v}(t,x)
    =\inf_{\alpha\in \mathcal{U}} \mathbb{E}\bigl[
    \int_{t}^{\theta^\alpha}
    \ell(s,X_s^{t,x,\alpha},\alpha_s)\,ds
    + \mathsf{v}(\theta^\alpha,X_{\theta^\alpha}^{t,x,\alpha})
    \bigr].
    \end{aligned}
\end{equation*}
\end{proposition}
To prove this result, the same technique employed in \cite[Theorem 3.5]{MR2806570} can be applied, and we only
indicate why its ingredients are available in our setting. First, since $\mathsf{v}$ is continuous, the weak dynamic programming principle of
\cite{MR2806570}, which is stated in terms of these envelopes, reduces to the classical
dynamic programming principle in the form of the statement. Second, the controlled
dynamics satisfy the flow and Markov properties. Indeed, by Theorem~\ref{main-thm-exist-uniqueness}, the
solution of \eqref{eqn-sweep-sto1} is pathwise unique. Therefore, for any stopping time $\theta$
with values in $[t,T]$, the restriction of $(X^{t,x,\alpha},K^{t,x,\alpha})$ to $[\theta,T]$
coincides with the solution started at $(\theta,X^{t,x,\alpha}_\theta)$, driven by
$(B_s-B_\theta)_{s\ge\theta}$ and controlled by $\alpha|_{[\theta,T]}$. Consequently,
conditionally on $\mathcal{F}_\theta$, the expected cost after $\theta$ is
$J(\theta,X^{t,x,\alpha}_\theta;\alpha)\ge \mathsf{v}(\theta,X^{t,x,\alpha}_\theta)$. This
gives the inequality ``$\ge$''. For the converse inequality, the continuity
of $J$ with respect to $(t,x)$ (see \eqref{prop-limit-J}) allows us to construct, by the usual covering argument,
$\varepsilon$-optimal controls on a countable partition of $\operatorname{gph}C$ and to paste
them after $\theta$, as in \cite{MR2806570} (see also \cite[Theorem 3.3]{MR2976505}).

\subsection{Hamilton--Jacobi--Bellman Equation}
We first introduce some notation before proving that the value function
is a viscosity solution of a suitable Hamilton--Jacobi--Bellman equation. For a given function $h\colon\operatorname{gph} C \to \R$, we denote
\begin{equation*}
h_*(\bar t,\bar x)
=
\liminf_{\substack{(t,x)\to(\bar t,\bar x)\\(t,x)\in \operatorname{gph} C}}
h(t,x)
\qquad\text{and}\qquad
h^*(\bar t,\bar x)
=
\limsup_{\substack{(t,x)\to(\bar t,\bar x)\\(t,x)\in \operatorname{gph} C}}
h(t,x).
\end{equation*}
Here $h_\ast$ and $h^\ast$ are the lower- and upper-semicontinuous envelopes of $h$, respectively (lsc and usc envelope for short). We define $\Theta\colon \R^d\times \gph C\to \R\cup\{-\infty\}$ given by
\begin{equation*}
    \Theta(\xi,t,x):= \sup\{\langle \xi,u\rangle : u\in N^P(C(t);x)\cap \mathbb{S}\}.
\end{equation*}
Since $t\tto C(t)$ is Hausdorff-continuous, $\Theta$ is upper-semicontinuous (see, e.g., \cite[Lemma 4.5]{sto-sweep-proc2026}). Moreover, With the convention $\sup\emptyset = -\infty$, $\Theta(\xi,t,x) = -\infty$ whenever $x\in \inte C(t)$. Define 
\begin{equation*}
\begin{aligned}
   \mathcal{L}(t,x,q,p,A,a) &:= q + \langle p,b(t,x,a)\rangle + \frac{1}{2}\text{tr}(\sigma(t,x,a)\sigma(t,x,a)^\top A),\\
     \mathcal{H}^{\ell}(t,x,q,p,A)&:=  \inf_{a\in U} \{\mathcal{L}(t,x,q,p,A,a)+ \ell(t,x,a)\}.
\end{aligned}
\end{equation*}
Since $U$ is compact, $\mathcal{H}^\ell$ is a continuous function. A test function of class $\mathcal C^{1,2}(\gph C)$ is understood
to be defined on a neighborhood of $\gph C$ in $[0,T]\times\R^d$. For $\phi\in \mathcal{C}^{1,2}(\gph C)$, we denote 
\begin{equation*}
\begin{aligned}
    \mathcal{L}_{\phi}(t,x,a) &:= \mathcal{L}(t,x,\partial_t\phi(t,x),\nabla_x\phi(t,x),D^2_x\phi(t,x),a)\\
    \mathcal{H}^\ell_\phi(t,x) &:= \mathcal{H}^\ell(t,x,\partial_t\phi(t,x),\nabla_x\phi(t,x),D^2_x\phi(t,x)).
\end{aligned}
\end{equation*}
We consider the following HJB equation
\begin{equation}\label{HJB-equation}\tag{HJB}
    \begin{aligned}
        \mathcal{H}^\ell_u(t,x) = 0, \forall x\in \inte C(t), t\in [0,T[, \ u(T,x)=g(x), \forall x\in C(T),
    \end{aligned}
\end{equation}
where additional Neumann-type conditions are satisfied on the boundary of the moving set.
Now, we define the notion of viscosity solutions to the above equation.
\begin{definition}\label{def-viscosity-HJB}
\begin{enumerate}[label = (\alph*)]
    \item An upper semicontinuous function $u\colon \gph C\to \R$ is a viscosity subsolution of \eqref{HJB-equation} if for all $(\bar t,\bar x)\in \gph C$ with $\bar t\in [0,T[$ and $\phi\in \mathcal{C}^{1,2}(\gph C)$ such that $u-\phi$ has a local maximum on $\gph C$ at $(\bar t,\bar x)$, we have
    \begin{equation}\label{eqn-HJB-sub}
        \max\{ \mathcal{H}^\ell_\phi(\bar t,\bar x),\Theta(-\nabla_x\phi(\bar t,\bar x),\bar t,\bar x) \}\geq 0,
    \end{equation}
    and $u(T,x)\leq g(x)$ for all $x\in C(T)$.
    \item A lower semicontinuous function $v\colon \gph C\to \R$ is a viscosity supersolution of \eqref{HJB-equation} if for all $(\bar t,\bar x)\in \gph C$ with $\bar t\in [0,T[$ and $\phi\in \mathcal{C}^{1,2}(\gph C)$ such that $v-\phi$ has a local minimum on $\gph C$ at $(\bar t,\bar x)$, we have
    \begin{equation}\label{eqn-HJB-super}
        \min\{\mathcal{H}^\ell_\phi(\bar t,\bar x),-\Theta(\nabla_x\phi(\bar t,\bar x),\bar t,\bar x) \}\leq 0,
    \end{equation}
    and $v(T,x)\geq g(x), \forall x\in C(T)$.
    \item We say that a given function $u\colon \gph C\to \R$ is a viscosity solution of \eqref{HJB-equation} if $u_\ast$ is a supersolution and $u^\ast$ is a subsolution.
\end{enumerate}    
\end{definition}

\begin{remark}
\begin{enumerate}[label = (\roman*)]
    \item Whenever $(t,x)\in \gph C$ such that $x\in \inte C(t)$, we have that for all $p\in \R^d$, $\Theta(p,t,x) = -\infty$. Therefore, \eqref{eqn-HJB-sub} is reduced to
        $\mathcal{H}^\ell_\phi(\bar t,\bar x)\geq 0$
    and \eqref{eqn-HJB-super} becomes $
        \mathcal{H}^\ell_\phi(\bar t,\bar x)\leq 0$.
    \item Suppose that $\forall t\in [0,T],C(t)\equiv C$ and there is a continuous function $\gamma\colon \R^d\to \R^d$ such that $N^P(C;x)\cap \mathbb{S}= \{\gamma(x)\}, \forall x\in \bd C$.
For instance, it holds when $C$ has smooth boundary. In this case,  $$-\Theta(-\nabla_x\phi(\bar t,\bar x),\bar t,\bar x) = \Theta(\nabla_x\phi(\bar t,\bar x),\bar t,\bar x) = \langle \nabla_x\phi(\bar t,\bar x),\gamma(\bar x)\rangle.$$
Therefore, the definition of viscosity sub/supersolution takes the form described in \cite[Definition 7.4]{MR1118699}, now in a time-dependent version. In general, we just have $$\Theta(-\nabla_x\phi(t,x),t,x)\geq-\Theta(\nabla_x\phi(t,x),t,x) \text{ for } x\in \bd C(t),$$ hence the notion of viscosity solutions in \cite[Definition 7.4]{MR1118699} does not coincide with the one given here. 
\item The equation that must be satisfied at the boundary corresponds to a homogeneous Neumann-type condition. More general nonhomogeneous boundary conditions have been studied in the literature (see, e.g., \cite{MR2421330, MR3926550, MR1613876, MR1082287, calixto2026stochastic}), where the smoothness of the underlying set is a crucial assumption in the analysis. We stress that, in the nonsmooth setting, these techniques do not readily extend. Addressing nonhomogeneous boundary conditions in this context therefore remains an interesting direction for future research.
\end{enumerate}
\end{remark}
We are going to prove that the value function $\mathsf{v}$ (see \eqref{value-function}) is a viscosity solution of \eqref{HJB-equation}. First, we prove that $\mathsf{v}$ is a viscosity subsolution.
\begin{proposition}\label{v-is-sub}
    The value function $\mathsf{v}$ is a viscosity subsolution of \eqref{HJB-equation}.
\end{proposition}
\begin{proof}
By Proposition \ref{v-continuous}, $\mathsf{v}$ is continuous, moreover, we have that for all $x\in C(T)$, $\mathsf{v}(T,x)= g(x)$. Consider $\phi\in \mathcal{C}^{1,2}(\gph C)$ such that $\mathsf{v}-\phi$ has a local maximum on $\gph C$ at $(\bar t,\bar x)\in \gph C$ with $\bar t\in [0,T[$, then there is $\epsilon>0$ and such that 
\begin{equation*}
    \mathsf{v}(t,x)-\phi(t,x)\leq \mathsf{v}(\bar t,\bar x)-\phi(\bar t,\bar x), \forall (t,x)\in \mathbb{B}_\epsilon(\bar t)\times\mathbb{B}_{\epsilon}(\bar x)\cap \gph C.
\end{equation*}
Suppose that $\Theta(-\nabla_x\phi(\bar t,\bar x),\bar t,\bar x)<0$.
Since $\Theta$ is upper semicontinuous and $\nabla_x\phi$ is continuous, there is $\epsilon'>0$ such that $$\forall (t,x)\in \mathbb{B}_{\epsilon'}(\bar t)\times\mathbb{B}_{\epsilon'}(\bar x)\cap \gph C: \Theta(-\nabla_x\phi(t,x),t,x)<0.$$
Then, take $\eta := \min \{\epsilon,\epsilon'\}$. Consider the stopping time $$\tau^a(h) := \inf\{ s\in [\bar t,\bar t+h] : (s,X^{\bar t,\bar x,\alpha^a}_s)\notin \mathbb{B}_{\eta}(\bar t)\times\mathbb{B}_\eta(\bar x) \}\wedge(\overline{t}+h)$$ where $\alpha^a \equiv a$ denotes a constant control for every $a\in U$. Observe that for fixed $\omega$, if $h$ is small enough, $\tau^a(h) = \bar t+h$.  
By virtue of Proposition \ref{DPP} and Itô's formula
\begin{equation*}
    \begin{aligned}
        0\leq& \ \mathbb{E}\bigl[
        \mathsf{v}(\tau^a(h),X^{\bar t,\bar x,\alpha^a}_{\tau^a(h)})
        + \int_{\bar t}^{\tau^a(h)}
        \ell(s,X^{\bar t,\bar x,\alpha^a}_s,\alpha^a_s)\,ds
        \bigr]
        -\mathsf{v}(\bar t,\bar x)\\
        \leq& \ \mathbb{E}\bigl[
        \phi(\tau^a(h),X^{\bar t,\bar x,\alpha^a}_{\tau^a(h)})
        + \int_{\bar t}^{\tau^a(h)}
        \ell(s,X^{\bar t,\bar x,\alpha^a}_s,\alpha^a_s)\,ds
        \bigr]
        -\phi(\bar t,\bar x)\\
        =& \ \mathbb{E}\bigl[
        \int_{\bar t}^{\tau^a(h)}
        (\mathcal{L}_\phi + \ell)
        (s,X_s^{\bar t,\bar x,\alpha^a},\alpha^a_s)\,ds
        \bigr]
        +\mathbb{E}\bigl[
        \int_{\bar t}^{\tau^a(h)}
        \langle \nabla_x\phi(s,X^{\bar t,\bar x,\alpha^a}_s),
        dK^{\bar t,\bar x,\alpha^a}_s\rangle
        \bigr].
    \end{aligned}
\end{equation*}
where we have used that 
\begin{equation*}
    \mathbb{E}\bigl[
    \int_{\bar t}^{\tau^a(h)}
    \langle \nabla_x\phi(s,X^{\bar t,\bar x,\alpha^a}_s),
    \sigma(s,X_s^{\bar t,\bar x,\alpha^a},\alpha^a_s)dB_s\rangle
    \bigr] = 0.
\end{equation*}
Since $|dK^{\bar t,\bar x,\alpha^a}_s|$-a.e., $\frac{-dK^{\bar t,\bar x,\alpha^a}_s}{|dK^{\bar t,\bar x,\alpha^a}_s|}\in N^P(C(s);X_s^{\bar t,\bar x,\alpha^a})\cap \mathbb{S}$ we have
\begin{equation*}
    \begin{aligned}
        0\leq & \ \mathbb{E}\bigl[
        \int_{\bar t}^{\tau^a(h)}
        (\mathcal{L}_\phi + \ell)
        (s,X_s^{\bar t,\bar x,\alpha^a},\alpha^a_s)\,ds
        \bigr]\\
        &+\mathbb{E}\bigl[
        \int_{\bar t}^{\tau^a(h)}
        \Theta(-\nabla_x\phi(s,X_s^{\bar t,\bar x,\alpha^a}),
        s,X_s^{\bar t,\bar x,\alpha^a})
        |dK^{\bar t,\bar x,\alpha^a}|
        \bigr]\\
        \leq& \ \mathbb{E}\bigl[
        \int_{\bar t}^{\tau^a(h)}
        (\mathcal{L}_\phi + \ell)
        (s,X_s^{\bar t,\bar x,\alpha^a},\alpha^a_s)\,ds
        \bigr].
    \end{aligned}
\end{equation*}
Then, dividing by $h$ and taking $h\to 0$, by dominated convergence theorem, we have $$\mathcal{L}_\phi(\bar t,\bar x,a) + \ell(\bar t,\bar x,a)\geq 0.$$ Since $a\in U$ was arbitrary,  $\mathcal{H}^\ell_\phi(\bar t,\bar x)\geq 0$. It follows that \eqref{eqn-HJB-sub} holds.
\end{proof}

Now, we pass to prove that $\mathsf{v}$ is a viscosity supersolution.
\begin{proposition}\label{v-is-super}
    The value function $\mathsf{v}$ is a viscosity supersolution of \eqref{HJB-equation}.
\end{proposition}
\begin{proof} By Proposition \ref{v-continuous}, $\mathsf{v}$ is continuous, moreover, we have that for all $x\in C(T)$, $\mathsf{v}(T,x)= g(x)$. Suppose that $\phi\in \mathcal{C}^{1,2}(\gph C)$ is a function such that $\mathsf{v}-\phi$ attains a local minimum on $\gph C$ at $(\bar t,\bar x)\in \gph C$ with $\bar t\in [0,T[$, i.e. 
\begin{equation}\label{eqn-min-super}
    \mathsf{v}(t,x)-\phi(t,x)\geq \mathsf{v}(\bar t,\bar x)-\phi(\bar t,\bar x), \forall (t,x)\in \mathbb{B}_\epsilon(\bar t)\times\mathbb{B}_\epsilon(\bar x)\cap \gph C.
\end{equation}
We can assume that the minimum is strict. By contradiction, suppose that \eqref{eqn-HJB-super} does not hold, then $-\Theta(\nabla_x\phi(\bar t,\bar x),\bar t,\bar x)>0\text{ and }\mathcal{H}^\ell_\phi(\bar t,\bar x)>0$. Since $\mathcal{H}^\ell$ is continuous, $\Theta$ is upper-semicontinuous and $\phi\in \mathcal{C}^{1,2}(\gph C)$, there is $\delta>0$ and $\bar \epsilon>0$ such that, 
\begin{equation}\label{eqn-H-continuity}
    \forall (t,x)\in \mathbb{B}_{\bar\epsilon}(\bar t)\times\mathbb{B}_{\bar\epsilon}(\bar x)\cap \gph C:\mathcal{H}^\ell_\phi(t,x)>\delta \text{ and } -\Theta(\nabla_x\phi(t,x),t,x)>0.
\end{equation}
Set $\eta := \min\{\epsilon,\bar \epsilon\}$ and $\mathcal{V} := \mathbb{B}_{\eta}(\bar t)\times \mathbb{B}_{\eta}(\bar x)$. Since $(\bar t,\bar x)$ is a strict local minimum, 
\begin{equation}\label{def-mu}
    \varkappa:=\min\{\mathsf{v}(t,x)-\phi(t,x)-(\mathsf{v}(\bar t,\bar x)-\phi(\bar t,\bar x)):(t,x)\in \gph C\cap \bd\mathcal{V}\}>0.    
\end{equation}
Now, we fix $\alpha\in \mathcal{U}$ and take the stopping time
\begin{equation*}
    \tau^\alpha := T\wedge\inf\{ s\in [\bar t,T] : (s,X^{\bar t,\bar x,\alpha}_s)\notin  \mathcal{V}\}.
\end{equation*}
Define $\mathsf{D}_\alpha := \{\omega\in \Omega : (\tau^\alpha, X_{\tau^\alpha}^{\bar t,\bar x,\alpha})\in \bd\mathcal{V}\}$. Observe that if $\omega\notin \mathsf{D}_\alpha$, then $\tau^\alpha(\omega) = T$. By virtue of Itô's formula and \eqref{def-mu}, we have
\begin{equation*}
    \begin{aligned}
    &\mathbb{E}\bigl[
    \bigl(\mathsf{v}(\tau^\alpha,X^{\bar t,\bar x,\alpha}_{\tau^\alpha})
    + \int_{\bar t}^{\tau^\alpha}
    \ell(s,X^{\bar t,\bar x,\alpha}_s,\alpha_s)\,ds
    \bigr)\mathbbm{1}_{\mathsf{D}_\alpha}\bigr]\\
    \geq& \ \mathbb{E}\bigl[
    \mathbbm{1}_{\mathsf{D}_\alpha}
    \int_{\bar t}^{\tau^\alpha}
    (\mathcal{L}_\phi+\ell)(s,X_s^{\bar t,\bar x,\alpha},\alpha_s)\,ds
    \bigr]
    +\mathbb{E}\bigl[
    \mathbbm{1}_{\mathsf{D}_\alpha}
    \int_{\bar t}^{\tau^\alpha}
    \langle \nabla_x\phi(s,X^{\bar t,\bar x,\alpha}_s),
    dK^{\bar t,\bar x,\alpha}_s\rangle
    \bigr]\\
    &+\mathbb{E}\bigl(
    (\mathsf{v}(\bar t,\bar x)+\varkappa)
    \mathbbm{1}_{\mathsf{D}_\alpha}\bigr)
    +\mathbb{E}\bigl[
    \mathbbm{1}_{\mathsf{D}_\alpha}
    \int_{\bar t}^{\tau^\alpha}
    \langle \nabla_x\phi(s,X^{\bar t,\bar x,\alpha}_s),
    \sigma(s,X_s^{\bar t,\bar x,\alpha},\alpha_s)dB_s\rangle
    \bigr].
    \end{aligned}
\end{equation*}
By virtue of \eqref{eqn-H-continuity} we have
\begin{equation*}
    \begin{aligned}
    &\mathbb{E}\bigl[
    \bigl(\mathsf{v}(\tau^\alpha,X^{\bar t,\bar x,\alpha}_{\tau^\alpha})
    + \int_{\bar t}^{\tau^\alpha}
    \ell(s,X^{\bar t,\bar x,\alpha}_s,\alpha_s)\,ds
    \bigr)\mathbbm{1}_{\mathsf{D}_\alpha}\bigr]\\
    \geq& \ \mathbb{E}\bigl(
    (\mathsf{v}(\bar t,\bar x)+\varkappa)
    \mathbbm{1}_{\mathsf{D}_\alpha}\bigr)
    +\mathbb{E}\bigl[
    \mathbbm{1}_{\mathsf{D}_\alpha}
    \int_{\bar t}^{\tau^\alpha}
    \langle \nabla_x\phi(s,X^{\bar t,\bar x,\alpha}_s),
    \sigma(s,X_s^{\bar t,\bar x,\alpha},\alpha_s)dB_s\rangle
    \bigr].
    \end{aligned}
\end{equation*}
        Moreover, by \eqref{eqn-min-super}, Itô's formula, \eqref{eqn-H-continuity} and the fact that $\tau^\alpha = T$ on $\Omega\setminus \mathsf{D}_\alpha$, we have
\begin{equation*}
    \begin{aligned}
        &\mathbb{E}\bigl[\bigl(
        \mathsf{v}(\tau^\alpha,X^{\bar t,\bar x,\alpha}_{\tau^\alpha})
        + \int_{\bar t}^{\tau^\alpha}
        \ell(s,X^{\bar t,\bar x,\alpha}_s,\alpha_s)\,ds
        \bigr)\mathbbm{1}_{\Omega\setminus\mathsf{D}_\alpha}\bigr]\\
        \geq& \ \mathbb{E}\bigl[
        \mathbbm{1}_{\Omega\setminus\mathsf{D}_\alpha}
        \int_{\bar t}^{\tau^\alpha}
        \mathcal{H}^\ell_\phi(s,X_s^{\bar t,\bar x,\alpha})\,ds
        \bigr]
        +\mathbb{E}\bigl(
        \mathsf{v}(\bar t,\bar x)
        \mathbbm{1}_{\Omega\setminus\mathsf{D}_\alpha}\bigr)\\
        &+\mathbb{E}\bigl[
        \mathbbm{1}_{\Omega\setminus\mathsf{D}_\alpha}
        \int_{\bar t}^{\tau^\alpha}
        -\Theta(\nabla_x\phi(s,X^{\bar t,\bar x,\alpha}_s),
        s,X_s^{\bar t,\bar x,\alpha})
        |dK^{\bar t,\bar x,\alpha}|
        \bigr]\\
        &+\mathbb{E}\bigl[
        \mathbbm{1}_{\Omega\setminus\mathsf{D}_\alpha}
        \int_{\bar t}^{\tau^\alpha}
        \langle \nabla_x\phi(s,X^{\bar t,\bar x,\alpha}_s),
        \sigma(s,X_s^{\bar t,\bar x,\alpha},\alpha_s)dB_s\rangle
        \bigr]\\
        \geq& \ \mathbb{E}\bigl(
        (T-\bar t)\delta
        \mathbbm{1}_{\Omega\setminus\mathsf{D}_\alpha}\bigr)
        +\mathbb{E}\bigl(
        \mathsf{v}(\bar t,\bar x)
        \mathbbm{1}_{\Omega\setminus\mathsf{D}_\alpha}\bigr)\\
        &+\mathbb{E}\bigl[
        \mathbbm{1}_{\Omega\setminus\mathsf{D}_\alpha}
        \int_{\bar t}^{\tau^\alpha}
        \langle \nabla_x\phi(s,X^{\bar t,\bar x,\alpha}_s),
        \sigma(s,X_s^{\bar t,\bar x,\alpha},\alpha_s)dB_s\rangle
        \bigr].
    \end{aligned}
\end{equation*}
By adding the two previous inequalities and noting that 
\begin{equation*}
    \mathbb{E}\bigl[
    \int_{\bar t}^{\tau^\alpha}
    \langle \nabla_x\phi(s,X^{\bar t,\bar x,\alpha}_s),
    \sigma(s,X_s^{\bar t,\bar x,\alpha},\alpha_s)dB_s\rangle
    \bigr] = 0.
\end{equation*}
we obtain that
\begin{equation*}
    \mathbb{E}\bigl[
    \mathsf{v}(\tau^\alpha,X^{\bar t,\bar x,\alpha}_{\tau^\alpha})
    + \int_{\bar t}^{\tau^\alpha}
    \ell(s,X^{\bar t,\bar x,\alpha}_s,\alpha_s)\,ds
    \bigr]
    \geq \mathsf{v}(\bar t,\bar x)
    + \min\{\varkappa,(T-\bar t)\delta\}.
\end{equation*}
Since $\alpha\in \mathcal{U}$ was arbitrary, we conclude that
\begin{equation*}
    \inf_{\alpha\in \mathcal{U}}\mathbb{E}\bigl[
    \mathsf{v}(\tau^\alpha,X^{\bar t,\bar x,\alpha}_{\tau^\alpha})
    + \int_{\bar t}^{\tau^\alpha}
    \ell(s,X^{\bar t,\bar x,\alpha}_s,\alpha_s)\,ds
    \bigr]
    \geq \mathsf{v}(\bar t,\bar x)
    + \min\{\varkappa,(T-\bar t)\delta\}.
\end{equation*}
However, it contradicts Proposition \ref{DPP}, hence $\mathsf{v}$ is a viscosity supersolution.
\end{proof}

\begin{corollary}\label{v-is-sol-HJB}
    The value function $\mathsf{v}$ is a viscosity solution of \eqref{HJB-equation}.
\end{corollary}
\begin{proof}
    Since $\mathsf{v}$ is continuous, by Propositions \ref{v-is-sub} \& \ref{v-is-super}, and Definition \ref{def-viscosity-HJB}, we conclude that $\mathsf{v}$ is a viscosity solution of \eqref{HJB-equation}.  
\end{proof}

\section{Comparison Principle}\label{sec6}

Now, we aim to establish that the value function $\mathsf{v}$ is the unique viscosity solution of \eqref{HJB-equation}. To cope with, we are going to establish a comparison principle in the same spirit of \cite[Proposition 3.4]{MR2421330}, just assuming the hypotheses stated in Section \ref{sec3}. We recall first some preliminary notation and results.\\
For $(q,p,A)\in \R\times \R^d\times \mathcal{S}^{d\times d}$, we define
\begin{equation*}
    \mathsf{T}_{(q,p,A)}u(t,s,x,y) := \frac{u(t,x)-u(s,y) - (t-s)q - \langle p,x-y\rangle - \frac{1}{2}(x-y)^\top A(x-y)}{\|x-y\|^2+|t-s|}.
\end{equation*}
Let $u$ be a given function, we recall the subjet of $u$ at $(\bar t,\bar x)\in \gph C$ is the subset of $\R\times \R^d\times \mathcal{S}^{d\times d}$ defined by
\begin{equation*}
    J^{2,-}_{\gph C}u(\bar t,\bar x)
    = \bigl\{ (q,p,A) : \
    \liminf_{\substack{
    (t,x)\to(\bar t,\bar x)\\
    (t,x)\in\gph C}}
    \mathsf{T}_{(q,p,A)}u(t,\bar t,x,\bar x)
    \geq 0 \bigr\}.
\end{equation*}
and the superjet of $u$ at $(\bar t,\bar x)\in \gph C$ as
\begin{equation*}
    \begin{aligned}
    J^{2,+}_{\gph C}u(\bar t,\bar x)
    = \bigl\{ (q,p,A) : \
    \limsup_{\substack{
    (t,x)\to(\bar t,\bar x)\\
    (t,x)\in\gph C}}
    \mathsf{T}_{(q,p,A)}u(t,\bar t,x,\bar x)
    \leq 0 \bigr\}.
    \end{aligned}
\end{equation*}
The limiting subjet, denoted by $\overline{J}_{\gph C}^{2,-}u(\bar t,\bar x)$, is defined as follows: an element $(q,p,A)$ belongs to $\overline{J}_{\gph C}^{2,-}u(\bar t,\bar x)$ if and only if there exist sequences $(t_n,x_n)\in \gph C $ and $(q_n,p_n,A_n)$ such that 
\begin{equation*}
    (t_n,x_n,u(t_n,x_n),q_n,p_n,A_n)\to (\bar t,\bar x, u(\bar t,\bar x), q,p,A)
\end{equation*}
and $(q_n,p_n,A_n)\in J^{2,-}_{\gph C}u(t_n,x_n), \forall n\in \N$. The limiting superjet $\overline{J}_{\gph C}^{2,+}u(\bar t,\bar x)$ is defined similarly. We have the following result from \cite[Lemma V.4.1]{MR2179357}.
\begin{lemma}\label{key-lemma}
Let $(t,x)\in \gph C$ be given, and let $u$ and $v$ be upper
semicontinuous and lower semicontinuous functions, respectively. Then $(q,p,A)\in J^{2,+}_{\gph C}u(t,x)$ if and only if there exists $\phi\in \mathcal{C}^{1,2}(\gph C)$ satisfying
\begin{equation}\label{eqn12324}
\left( \partial_t\phi( t, x), \, D_x \phi(t, x), \, D_x^2 \phi( t, x) \right) = (q,p,A),
\tag{4.4}
\end{equation}
such that $u - \phi$ achieves a local maximum on $\gph C$ at $( t, x)\in \gph C$. Similarly, $(q,p,A)\in J^{2,-}_{\gph C}v(t,x)$ if and only if there exists $\phi\in \mathcal{C}^{1,2}(\gph C)$ satisfying \eqref{eqn12324} such that $v - \phi$ achieves a local minimum on $\gph C$ at $(t,x)\in \gph C$.
\end{lemma}
The above lemma allows us to prove a characterization for being a viscosity subsolution (resp. supersolution) in terms of the limiting superjet (resp. subjet).
\begin{proposition}\label{subsupjet-viscosity}
    Let $u,v\colon \gph C\to \R$ be two functions such that $u$ is usc and $v$ is lsc. Then,
    \begin{enumerate}[label = (\alph*)]
    \item  If $u$ is a viscosity subsolution of \eqref{HJB-equation} if and only if $u(T,x)\leq g(x), \forall x\in C(T)$ and for all $(\bar t,\bar x)\in \gph C$ with $\bar t\in [0,T[$
        \begin{equation*}
            \forall (q,p,A)\in \overline{J}_{\gph C}^{2,+}u( \bar t, \bar x) : \max\{\mathcal{H}^{\ell}(\bar t,\bar x,q,p,A),\Theta(-p, \bar t, \bar x) \}\geq 0,
        \end{equation*}
       \item If $v$ is a viscosity supersolution of \eqref{HJB-equation} if and only if $v(T,x)\geq g(x), \forall x\in C(T)$ and  for all $(\bar t,\bar x)\in \gph C$ with $\bar t\in [0,T[$
        \begin{equation*}
            \forall (q,p,A)\in \overline{J}_{\gph C}^{2,-}v( \bar t, \bar x) : \min\{\mathcal{H}^{\ell}( \bar t, \bar x,q,p,A),-\Theta(p, \bar t, \bar x) \}\leq 0,
        \end{equation*}
        \end{enumerate}
\end{proposition}
\begin{proof}
We prove \emph{(a)}, the assertion \emph{(b)} follows by an analogous argument. The implication $(\Leftarrow)$ is direct from Lemma \ref{key-lemma}. To prove $(\Rightarrow)$, fix $(\bar t,\bar x)\in \gph C$ with $\bar t<T$. Take an element $(q,p,A)\in \overline{J}_{\gph C}^{2,+}u( \bar t, \bar x)$, then there are sequences $(t_n,x_n)\subset \gph C $ and $(q_n,p_n,A_n)$ such that
\begin{equation*}
    (t_n,x_n)\to (\bar t,\bar x), (q_n,p_n,A_n)\to (q,p,A), u(t_n,x_n)\to u(\bar t,\bar x)
\end{equation*}
and $\forall n\in \N : (q_n,p_n,A_n)\in J_{\gph C}^{2,+}u( t_n, x_n)$. Since $t_n\to \bar t$ and $\bar t<T$, there is $n_0\in \N$, such that $\forall n\geq n_0 : t_n<T$. By using Lemma \ref{key-lemma} and the fact that $u$ is a viscosity subsolution, we have that 
    \begin{equation}\label{eq-ref-seq111}
        \max\{ \mathcal{H}^{\ell}(t_n, x_n,q_n,p_n,A_n),\Theta(-p_n, t_n, x_n) \}\geq 0, \forall n\geq n_0.
    \end{equation}
    Since $\Theta$ is usc and $\H^{\ell}$ is continuous, we have that the function $$(t,x,r,q,p,A)\mapsto \max\{ \mathcal{H}^{\ell}(t, x,q,p,A),\Theta(-p, t, x) \}$$
    is usc. Therefore, taking $\limsup$ in \eqref{eq-ref-seq111} we get that $$\max\{  \mathcal{H}^{\ell}(\bar t,\bar x,q,p,A),\Theta(-p,\bar t,\bar x) \}\geq 0,$$ concluding the desired.
\end{proof}

Before stating the comparison principle, we compare it with
\cite[Theorem~2.8]{MR3926550}, which provides a comparison result for
fully nonlinear parabolic equations with oblique derivative boundary conditions on
time-dependent domains. In order to apply that result in our setting, one would need to
prescribe a single-valued reflection field $\gamma$ which is, in our case, a (sufficiently smooth)
selection of the normal cone, that is, $\gamma(t,x)\in N^P(C(t);x)\cap\mathbb{S}$ for all
$(t,x)\in\operatorname{gph}C$ with $x\in\operatorname{bdry}C(t)$. Such a selection does not
exist for many simple sets of interest that satisfy \ref{proxreg-stand-cond}--\ref{regular-stand-cond}, for instance, if $C(t)\equiv[0,1]^2$, which is a convex, closed set with nonempty interior in $\R^2$. By contrast, our approach treats the boundary condition through
the full proximal normal cone, via the function $\Theta$ introduced in
Section~\ref{sec5}, and therefore applies to such sets. For this reason, we cannot
simply invoke \cite[Theorem~2.8]{MR3926550}, and we give a proof of the comparison
principle that adapts its main ideas to the set-valued normal cone.
\begin{theorem}\label{comparison-thm}
    Suppose that \ref{proxreg-stand-cond}--\ref{regular-stand-cond} hold. Consider a viscosity subsolution $u$ and a viscosity supersolution $v$. Then, $u\leq v$ on $\gph C\cap ]0,T]\times \R^d$.
\end{theorem}
\begin{proof} As in \cite[Proof of Theorem 8.2]{MR1118699}, note that $u_\beta:=u-\frac{\beta}{t}$ is still a subsolution on $\gph C\cap]0,T]\times \R^d$, and if $u_\beta\leq v$ for all $\beta>0$ small enough, it implies that $u\leq v$, then without loss of generality, we will assume that $\lim_{t\searrow 0}u(t,x) =-\infty$ uniformly on $\gph C$.  
 Note that $u-v$ is usc. By contradiction, suppose that 
\begin{equation}\label{eqn-contradiction}
    \delta := \max_{(t,x)\in \gph C} u(t,x)-v(t,x) >0.
\end{equation}
Consider the function $\Phi$  given in \ref{regular-stand-cond} and define
\begin{equation*}
    \hat\Phi(t,x,a) := \partial_t\Phi(t,x) +\langle \nabla_x\Phi( t,x),b(t,x,a)\rangle +\frac{1}{2} \cdot \text{tr}(\sigma(t, x,a)\sigma(t,x,a)^\top D^2_x \Phi(t,x)).
\end{equation*}
Take $s_1,s_2>0$ such that
\begin{equation*}
    s_1 >\sup\{|\Phi(t,x)| : (t,x)\in \gph C\} \text{ and }s_2> \sup\{ |\hat{\Phi}(t,x,a)| : (t,x,a)\in \gph C\times U \}.
\end{equation*}
Fix a parameter $0<\eta<\frac{\delta}{4s_1 + 2(s_2+1)T}$ and take $\gamma := 2(s_2+1)\eta$. For every $\epsilon>0$, define the function
\begin{equation*}
    \varphi_\epsilon(t,x,y) := \frac{1}{2\epsilon}\|x-y\|^2 - \eta \Phi(t,x) - \eta \Phi(t,y)-\gamma t
\end{equation*}
and take $(t_\epsilon,x_\epsilon,y_\epsilon)$ a maximum of $(t,x,y)\mapsto u(t,x)-v(t,y)-\varphi_\epsilon(t,x,y)$ on the set $\{(t,x,y) : x,y\in C(t)\}$.\\
\emph{{\bf Claim 1:} There exist $(\bar t,\bar x)\in \gph C$ and a sequence $(\epsilon_n)\to 0$ such that the following convergences hold when $n\to \infty$: $x_{\epsilon_n}\to \bar x$, $y_{\epsilon_n}\to \bar x$,  $t_{\epsilon_n}\to \bar t$ and $\frac{1}{2\epsilon_n}\|x_{\epsilon_n}-y_{\epsilon_n}\|^2\to 0$. Moreover,
$(\bar t,\bar x)$ is a maximum on $\gph C$ of the function
\begin{equation}\label{func-aux1}
    (t,x)\mapsto u(t,x)-v(t,x)+2\eta\Phi(t,x)+\gamma t.
\end{equation}}
\emph{Proof of Claim 1:} Note that for all $\epsilon>0$ and $(t,x)\in \gph C$
\begin{equation}\label{eq-ineq-max-eps}
    \begin{aligned}
    u(t_\epsilon,x_\epsilon)-v(t_\epsilon,y_\epsilon)-\varphi_\epsilon(t_\epsilon,x_\epsilon,y_\epsilon) &\geq u(t,x)-v(t,x)-\varphi_\epsilon(t,x,x)\\
    &=u(t,x)-v(t,x)+2\eta \Phi(t,x)+\gamma t.
    \end{aligned}
\end{equation}
Since $\gph C$ is bounded, there is a sequence $(\epsilon_n)$ converging to $0$ and $\bar t\in [0,T]$, $\bar x,\bar y\in C(\bar t)$ such that $x_{\epsilon_n}\to \bar x$, $y_{\epsilon_n}\to \bar y$ and $t_{\epsilon_n}\to \bar t$. Note that \eqref{eq-ineq-max-eps} implies that for all $n\in \N$ and $(t,x)\in \gph C$
\begin{equation}\label{eq-ineq-max-eps2}
    \varphi_{\epsilon_n}(t_{\epsilon_n},x_{\epsilon_n},y_{\epsilon_n})+(u(t,x)-v(t,x))\leq  (u(t_{\epsilon_n},x_{\epsilon_n})-v(t_{\epsilon_n},y_{\epsilon_n}))-2\eta\Phi(t,x)-\gamma t.
\end{equation}
Taking $n\to \infty$ and using that $u-v$ is usc yield
\begin{equation}\label{eqn-limsup1}
    \limsup_{n\to \infty}\varphi_{\epsilon_n}(t_{\epsilon_n},x_{\epsilon_n},y_{\epsilon_n})+(u(t,x)-v(t,x))\leq (u(\bar t,\bar x)-v(\bar t,\bar y)) - 2\eta\Phi(t,x)-\gamma t.
\end{equation}
Since $\displaystyle\limsup_{n\to \infty}\varphi_{\epsilon_n}(t_{\epsilon_n},x_{\epsilon_n},y_{\epsilon_n})\geq 0$ and the above inequality holds for all $(t,x)\in \gph C$, we have that $\bar t>0$. Note that 
\begin{equation}\label{eqn-limsup2}
    \limsup_{n\to \infty}\varphi_{\epsilon_n}(t_{\epsilon_n},x_{\epsilon_n},y_{\epsilon_n}) =-\eta\Phi(\bar t,\bar x)-\eta\Phi(\bar t,\bar y)- \gamma\bar t+ \limsup_{n\to \infty}\frac{1}{2\epsilon_n}\|x_{\epsilon_n}-y_{\epsilon_n}\|^2.
\end{equation}
It follows that 
\begin{equation*}
    \limsup_{n\to \infty}\frac{1}{2\epsilon_n}\|x_{\epsilon_n}-y_{\epsilon_n}\|^2\leq v(\bar t,\bar x)-v(\bar t,\bar y) +\eta(\Phi(\bar t,\bar y)-\Phi(\bar t,\bar x))
\end{equation*}
It means that $(\frac{1}{2\epsilon_n}\|x_{\epsilon_n}-y_{\epsilon_n}\|^2)$ is necessarily bounded, therefore, since $\epsilon_n\to 0$, we have $\|x_{\epsilon_n}-y_{\epsilon_n}\|\to 0$, hence $\bar x = \bar y$. From \eqref{eqn-limsup1} and \eqref{eqn-limsup2} we get 
\begin{equation*}
    \begin{aligned}
    &\limsup_{n\to \infty}\frac{1}{2\epsilon_n}\|x_{\epsilon_n}-y_{\epsilon_n}\|^2 +(u(t,x)-v(t,x)+2\eta \Phi(t,x)+\gamma t)\\
    & \ \ \ \ \ \ \leq   u(\bar t,\bar x)-v(\bar t,\bar x)+2\eta \Phi(\bar t,\bar x)+\gamma\bar t.
    \end{aligned}
\end{equation*}
where the last inequality holds for all $(t,x)\in \gph C$. We conclude that $\displaystyle\lim_{n\to \infty}\frac{1}{2\epsilon_n}\|x_{\epsilon_n}-y_{\epsilon_n}\|^2 = 0$ and $(\bar t,\bar x)$ attains the maximum of the function \eqref{func-aux1}.\\
From now on, we use the notation $\varphi_n := \varphi_{\epsilon_n}$, $x_n := x_{\epsilon_n}$, $y_n := y_{\epsilon_n}$ and $t_n := t_{\epsilon_n}$.\\
\emph{{\bf Claim 2:} $\bar t\neq T$.}\\
\emph{Proof of Claim 2:} Indeed, suppose the contrary, i.e. $\bar t = T$, since $(\bar t,\bar x)$ attains the maximum on $\gph C$ of \eqref{func-aux1}, we have 
\begin{equation*}
    u(T,\bar x)-v(T,\bar x)+2\eta\Phi(T,\bar x)+\gamma T\geq u(t,x)-v(t,x)+2\eta \Phi(t,x)+\gamma t,\forall (t,x)\in \gph C
\end{equation*}
Moreover, $u(T,\bar x) \leq g(\bar x)\leq  v(T,\bar x)$ since $u$ (resp. $v$) is a viscosity subsolution (resp. supersolution), then for all $(t,x)\in \gph C$
\begin{equation*}
    u(t,x)-v(t,x)\leq 2\eta(\Phi(T,\bar x)-\Phi(t,x)) + \gamma(T-t)\leq 4\eta s_1 + \gamma T = \eta(4s_1 + 2(s_2+1)T)
\end{equation*}
thus, $\delta\leq \eta(4s_1 + 2(s_2+1)T)$, which contradicts the choice of $\eta$, and it concludes the claim.\\
Since $\bar t\neq T$ and $t_n\to \bar t $, we suppose without loss of generality that $t_n\neq T$ for all $n\in \N$.Define $p_n := \nabla_x \varphi_n(t_n,x_n,y_n)$ and $\hat{p}_n := \nabla_y \varphi_n(t_n,x_n,y_n)$.\\
\emph{{\bf Claim 3:} For all $n\in \N$ big enough
    $\Theta(-p_n,t_n,x_n)<0\text{ and }\Theta(-\hat{p}_n,t_n,y_n)<0$.}\\
\emph{Proof of Claim 3:} Indeed, note that
\begin{equation*}
    \begin{aligned}
    \Theta(-p_n,t_n,x_n)
    =& \ \sup\left\{\frac{1}{\epsilon_n}\langle z,y_n-x_n\rangle +\eta \langle z,\nabla_x\Phi(t_n,x_n)\rangle: z\in N^P(C(t_n);x_n)\cap \mathbb{S}\right\}\\
    \leq& \ \frac{1}{2\rho\epsilon_n}\|y_n-x_n\|^2-\mu\eta,
    \end{aligned}
\end{equation*}
where we used \ref{regular-stand-cond} and the prox-regularity of $C(t_n)$.
Since we have $\frac{1}{2\epsilon_n}\|y_n-x_n\|^2\to 0$, we have that $\Theta(-p_n,t_n,x_n)<0$ for all $n\in \N$ big enough. It is possible to prove in a similar way as before that  $\Theta(-\hat{p}_n,t_n,y_n)<0$ for all $n\in \N$ big enough.\\
We apply \cite[Lemma~6.1]{MR3926550} after reversing time. Set
$\widetilde C(s)=C(T-s)$, $\tilde u(s,x)=u(T-s,x)$,
$\tilde v(s,x)=-v(T-s,x)$ and $\tilde\varphi_n(s,x,y)=\varphi_n(T-s,x,y)$.
The graph of $\widetilde C$ is locally compact. By Claim~3 and the upper
semicontinuity of $\Theta$, for $n$ sufficiently large and
$(s,z,p)$ near $(T-t_n,x_n,p_n)$, the boundary term $\Theta(-p,T-s,z)$
is negative. This also holds near $(T-t_n,y_n,\hat p_n)$. Consequently,
for $(a,p,A)$ in the corresponding superjets of $\tilde u$ and $\tilde v$,
respectively, Proposition~\ref{subsupjet-viscosity} gives
\begin{equation*}
 \mathcal H^\ell(T-s,z,-a,p,A)\geq0,
 \qquad \mathcal H^\ell(T-s,z,a,-p,-A)\leq0 .
\end{equation*}
In either case $a$ is bounded above for bounded $A$, since $p$ is in a
fixed neighborhood and $b,\sigma,\ell$ are bounded. This verifies the
time-derivative hypothesis of \cite[Lemma~6.1]{MR3926550}.
Changing back to the original time, we obtain
\begin{equation}\label{jetishii1}
\left(q_n, p_n, M_n\right)\in \overline{J}^{2,+}_{\gph C}u(t_n,x_n), \ \ \left(-\hat{q}_n, -\hat{p}_n, N_n\right)\in \overline{J}^{2,-}_{\gph C}v(t_n,y_n),
\end{equation}
where $q_n+\hat{q}_n = \partial_t\varphi_n(t_n,x_n,y_n)$
\begin{equation}\label{eqn-ishii-matrix}
    \begin{bmatrix}
M_n & 0 \\
0 & -N_n
\end{bmatrix}\leq D^{2}_{x,y}\varphi_n(t_n,x_n,y_n) + \epsilon_n D^{2}_{x,y}\varphi_n(t_n,x_n,y_n)^2
\end{equation}
in the sense of symmetric matrices. By Proposition \ref{subsupjet-viscosity} and \eqref{jetishii1} we have that
\begin{align}
    &\max\bigl\{
    \mathcal{H}^{\ell}(t_n,x_n,q_n,p_n,M_n),
    \Theta(-p_n,t_n,x_n)
    \bigr\}\geq 0,
    \label{eqn-1-subsol}\\
    &\min\bigl\{
    \mathcal{H}^{\ell}(t_n,y_n,-\hat{q}_n,-\hat{p}_n,N_n),
    -\Theta(-\hat{p}_n,t_n,y_n)
    \bigr\}\leq 0.
    \label{eqn-1-supersol}
\end{align}
\emph{{\bf Claim 4:} For all $n\in \N$ big enough
\begin{equation*}
    \mathcal{H}^{\ell}(t_n,x_n,q_n, p_n, M_n)\geq 0 \text{ and } \mathcal{H}^{\ell}(t_n,y_n,-\hat{q}_n,-\hat{p}_n,N_n)\leq 0.
\end{equation*}
}
\emph{Proof of Claim 4:} It follows from \eqref{eqn-1-subsol}, \eqref{eqn-1-supersol} and Claim 3.\\
\emph{{\bf Claim 5:} The conclusion of Theorem \ref{comparison-thm} holds.}\\
\emph{Proof of Claim 5:} From Claim 4 we have
\begin{equation*}
    0\leq \mathcal{H}^{\ell}(t_n,x_n,q_n, p_n, M_n)-\mathcal{H}^{\ell}(t_n,y_n,-\hat{q}_n,-\hat{p}_n,N_n).
\end{equation*}
Since $U$ is compact, there is a sequence $(a_n)\subset U$, which converges up to a subsequence to $\bar{a}\in U$, thus
\begin{small}
\begin{equation}\label{eqn-bef-limit1}
    \begin{aligned}
        0\leq  & \  \mathcal{L}(t_n,x_n,q_n,p_n,M_n,a_n) - \mathcal{L}(t_n,y_n,-\hat{q}_n,-\hat{p}_n,N_n,a_n) \\
        &+ \ell(t_n,x_n,a_n)-\ell(t_n,y_n,a_n).
    \end{aligned}
\end{equation}
\end{small}
Observe that $\displaystyle\lim_{n\to \infty}\ell(t_n,x_n,a_n)-\ell(t_n,y_n,a_n)=0$. 
On the other hand, define $\sigma_n := \sigma(t_n,x_n,a_n)$ and $\tilde{\sigma}_n:= \sigma(t_n,y_n,a_n)$, thus
\begin{equation}\label{eqn-mathcal{L}1}
    \begin{aligned}
    &\mathcal{L}(t_n,x_n,q_n,p_n,M_n,a_n) - \mathcal{L}(t_n,y_n,-\hat{q}_n,-\hat{p}_n,N_n,a_n)\\
    =& \ (q_n+\hat q_n) + \langle p_n,b(t_n,x_n,a_n)\rangle + \langle \hat p_n,b(t_n,y_n,a_n)\rangle\\
    &+\frac{1}{2}\text{tr}(\sigma_n^\top M_n\sigma_n - \tilde{\sigma}_n^\top N_n\tilde{\sigma}_n)\\
    \leq& \ \partial_t\varphi_n(t_n,x_n,y_n) + \langle p_n + \hat p_n , b(t_n,x_n,a_n) \rangle + \|\hat p_n\|\cdot L_b \|y_n-x_n\|\\
    &+\frac{1}{2}\text{tr}(\sigma_n^\top M_n\sigma_n - \tilde{\sigma}_n^\top N_n\tilde{\sigma}_n).
    \end{aligned}
\end{equation}
Define $\mathscr{R}_n := D^{2}_{x,y}\varphi_n(t_n,x_n,y_n)$. By using \eqref{eqn-ishii-matrix} we have that
\begin{equation*}
    \begin{aligned}
        &\operatorname{tr}(\sigma_n^\top M_n\sigma_n - \tilde{\sigma}_n^\top N_n\tilde{\sigma}_n)\\
        &=
\operatorname{tr}
\left(
\begin{bmatrix}
\sigma_n\sigma_n^\top & \sigma_n\tilde{\sigma}_n^\top \\
\tilde{\sigma}_n\sigma_n^\top & \tilde{\sigma}_n\tilde{\sigma}_n^\top
\end{bmatrix}
\begin{bmatrix}
M_n & 0 \\
0 & -N_n
\end{bmatrix}
\right)\leq \operatorname{tr}
\left(
\begin{bmatrix}
\sigma_n\sigma_n^\top & \sigma_n\tilde{\sigma}_n^\top \\
\tilde{\sigma}_n\sigma_n^\top & \tilde{\sigma}_n\tilde{\sigma}_n^\top
\end{bmatrix}
(\mathscr{R}_n + \epsilon_n\mathscr{R}_n^2)
\right)
    \end{aligned}
\end{equation*}
and we can see that 
\begin{equation*}
    \begin{aligned}
    \lim_{n\to \infty}\operatorname{tr}
\left(
\begin{bmatrix}
\sigma_n\sigma_n^\top & \sigma_n\tilde{\sigma}_n^\top \\
\tilde{\sigma}_n\sigma_n^\top & \tilde{\sigma}_n\tilde{\sigma}_n^\top
\end{bmatrix}
(\mathscr{R}_n + \epsilon_n\mathscr{R}_n^2)
\right)= -2\eta \cdot \text{tr}(D^2_x \Phi(\bar t,\bar x)\sigma(\bar t,\bar x,\bar{a})\sigma(\bar t,\bar x,\bar{a})^\top ).
\end{aligned}
\end{equation*}
Moreover, the following convergences hold when $n\to \infty$
\begin{equation*}
\begin{aligned}
&\partial_t\varphi_n(t_n,x_n,y_n)\to -2\eta\partial_t\Phi(\bar t,\bar x)-\gamma, 
    p_n+\hat p_n\to -2\eta \nabla _x\Phi(\bar t,\bar x)\\
    & \ \ \ \ \ \ \ \ \ \ \ \ \ \ \ \  \text{ and }
    \|\hat p_n\|\cdot L_b \|y_n-x_n\| \to 0.
    \end{aligned}
\end{equation*}
Taking limit in \eqref{eqn-mathcal{L}1}, we get
\begin{small}
\begin{equation*}
    \begin{aligned}
        &\limsup_{n\to \infty}\mathcal{L}(t_n,x_n,q_n,p_n,M_n,a_n) - \mathcal{L}(t_n,y_n,-\hat{q}_n,-\hat{p}_n,N_n,a_n)\\
        \leq & \  -2\eta\partial_t\Phi(\bar t,\bar x) - \gamma -2\eta \langle \nabla_x\Phi(\bar t,\bar x),b(\bar t,\bar x,\bar{a})\rangle -\eta \cdot \text{tr}(\sigma(\bar t,\bar x,\bar{a})\sigma(\bar t,\bar x,\bar{a})^\top D^2_x \Phi(\bar t,\bar x)).
    \end{aligned}
\end{equation*}
\end{small}
Hence, by \eqref{eqn-bef-limit1} and the last inequality we have
\begin{small}
\begin{equation*}
    \begin{aligned}
    \frac{\gamma}{2\eta}\leq& \   -\partial_t\Phi(\bar t,\bar x) -\langle \nabla_x\Phi(\bar t,\bar x),b(\bar t,\bar x,\bar{a})\rangle -\frac{1}{2} \cdot \text{tr}(\sigma(\bar t,\bar x,\bar{a})\sigma(\bar t,\bar x,\bar{a})^\top D^2_x \Phi(\bar t,\bar x))\leq s_2
    \end{aligned}
\end{equation*}
\end{small}
however $\frac{\gamma}{2\eta}  = s_2+1 $
which contradicts the last inequality. We conclude that $\delta\leq 0$. Then $u\leq v$ on $]0,T]\times \R^d\cap\gph C$.
\end{proof}

\begin{corollary}
    The value function $\mathsf{v}$ is the unique viscosity solution of \eqref{HJB-equation} on $]0,T]\times \R^d\cap \gph C$. In particular, the value function is the unique continuous viscosity solution of  \eqref{HJB-equation} on $\gph C$.
\end{corollary}
\begin{proof}
    The first assertion follows from Theorem \ref{comparison-thm} and Corollary \ref{v-is-sol-HJB}. On the other hand, if $v$ is a continuous viscosity solution, we have that $\mathsf{v} = v $ on $\gph C\cap ]0,T]\times \R^d$. Taking $x\in C(0)$, we choose $x_t\in \Proj_{C(t)}(x)$ for $t>0$, and the Hausdorff continuity implies that $x_t\to x$ when $t\searrow 0$, thus $\mathsf{v}(0,x) = v(0,x)$, hence $\mathsf{v} = v$ on $\gph C$.
\end{proof}
\bibliographystyle{siamplain}
\bibliography{references}

\appendix 

\section{Proof of Lemma \ref{smooth-center-lemma}}\label{proof-smooth-center-lemma} By \cite[Lemma 2.6]{sto-sweep-proc2026} and an argument of compactness, we get a partition of $[0,T]$ given by $\{t_i\}_{i=0}^N$ with $t_0=0$ and $t_N = T$, and also there are $(a_i)_{i=0}^{N-1}$ and $(r_i)_{i=0}^{N-1}$ such that $\B_{r_i}(a_i)\subset C(t)$ on $[t_i,t_{i+1}]$. We set $\ell:= \min r_i>0$. We consider the set-valued mapping $$G\colon t\tto \{x\in \R^d\colon  \exists \delta>0, \B_{\ell/2+\delta}(x)\subset C(t)\}.$$
\emph{{\bf Claim 1:} $G$ takes convex and nonempty values and is lower semicontinuous \footnote{$G\colon[0,T]\rightrightarrows\mathbb{R}^d$ is said to be
\emph{lower semicontinuous} if, for every $\bar t\in[0,T]$ and every open set
$U\subset\mathbb{R}^d$ such that $G(\bar t)\cap U\neq\emptyset$, the set
$
\{t\in[0,T] : G(t)\cap U\neq\emptyset\}
$
is a neighborhood of $\bar t$ in $[0,T]$.}.}\\
\emph{Proof of Claim 1:} Due to the election of $\ell$, $G(t)\neq\emptyset$. For other side, since $C(t)$ is convex, it is not difficult to see that $G(t)$ is convex. It remains to check that $G$ is lower semicontinuous (lsc). Indeed, let $U$ be an open set of $\R^d$ and $\bar t\in [0,T]$ such that $G(\bar t)\cap U\neq\emptyset$, so there are $\bar x\in U$ and $\delta>0$ such that $\B_{\ell/2 + \delta}(\bar x)\subset C(\bar t)$, then $\B_{\ell/2+\delta/2}(\bar x)\subset \inte C(\bar t)$. By \cite[Lemma 2.2.3.-(b)]{MR1231975}, there is $\eta>0$ such that for all $t\in [0,T]$ with $|t-\bar t|<\eta$, $\B_{\ell/2+\delta/2}(\bar x)\subset C(t)$, thus $\{s\in [0,T]\colon G(s)\cap U\neq\emptyset \}$ contains $]\bar t-\eta,\bar t+\eta[\cap [0,T]$, and then $G$ is lsc.\\
\emph{{\bf Claim 2:} The set-valued mapping $M\colon t\tto \cl \ G(t)$ has a continuous selection.}\\
\emph{Proof of Claim 2:} By \cite[Proposition 6.1.19]{MR2527754}, $M$ is still lower-semicontinuous, hence it satisfies the hypothesis of Michael' Selection Theorem (see \cite[Theorem 3.2'']{MR77107}), then $M$ has a continuous selection.\\
\emph{{\bf Claim 3:} Conclusion of Lemma \ref{smooth-center-lemma} holds.}\\
\emph{Proof of Claim 3:} Let $f$ be the continuous selection of $M$. Since $C(t)$ is closed, it yields $\B_{\ell/2}(f(t))\subset C(t),\forall t\in [0,T]$. To finalize, since $f$ is a continuous function, by density, there is $\phi\in \mathcal{C}^\infty([0,T];\R^d)$ such that $\|f-\phi\|_\infty<\frac{\ell}{4}$, thus $
    \mathbb{B}_{\ell/4}(\phi(t))\subset C(t), \forall t\in [0,T] $, which concludes the proof taking $r := \ell/4$.\qedsym

\section{Proof of Proposition \ref{convex-holes-H4}}\label{app-proof-convex-holes}
\emph{(a)}: From \cite[Exercise 11.26]{Clarke1998}, we have that $N^P(D(t);x) = \R_+\nabla g(t,x)$ for all $x\in \bd D(t)$ and $t\in [0,T]$. Take $\mu = \eta$ and $\Phi = -g$, then for $t\in [0,T]$ and $x\in \bd D(t)$, we note that $\nabla g(t,x) \neq 0$ and
\begin{equation*}
    \bigl\langle \nabla \Phi(t,x),
    \frac{\nabla g(t,x)}{\|\nabla g(t,x)\|} \bigr\rangle
    =
    \bigl\langle -\nabla g(t,x),
    \frac{\nabla g(t,x)}{\|\nabla g(t,x)\|} \bigr\rangle
    = -\|\nabla g(t,x)\|\leq -\mu.
\end{equation*}
    Hence, \ref{regular-stand-cond} holds.
    
    \emph{(b)}: Define $\hat D(t) := C(t)\cap \bigcap_{i=1}^m D_i(t)$. Note that 
\begin{equation*}
    \bd \hat D(t) = \bd C(t)\cup\bigcup_{i=1}^m \bd D_i(t), \forall t\in [0,T].
\end{equation*}
By Proposition \ref{thm-convex-H4}, $C$ satisfies \ref{regular-stand-cond} for some function $\Psi$ and constant $\gamma>0$. Define $\partial C := \gph (\bd C)$ and $\partial D_i := \gph (\bd D_i)$. By hypothesis, we have $\partial C$, $\partial D_1, \dots, \partial D_m$ are pairwise disjoint. The graph $\partial C$ is compact by Hausdorff continuity of the boundaries of convex sets
(see \cite[Proposition 4.1]{sto-sweep-proc2026}) and boundedness. For each $i$,
$\partial D_i\subset\gph C$. If $(t_j,x_j)\in\partial D_i$ converges to $(t,x)$,
then $g_i(t,x)=0$ and $\|\nabla_x g_i(t,x)\|\geq\eta_i>0$.
The spatial sign change of $g_i(t,\cdot)$ at $x$ gives $(t,x)\in\partial D_i$.
Thus each $\partial D_i$ is compact. Hence, there exist pairwise disjoint open sets $U,U_1,\dots, U_m$ of $[0,T]\times \R^d$ such that $\partial C\subset U$ and $\partial D_i\subset U_i, \forall i\in [\![1,m]\!]$. By \cite[Proposition 4.31]{MR1681462} there are open sets with compact closure $V, V_1,\dots,V_m$ such that
    \begin{equation*}
        \partial C  \subset V\subset \overline{V}\subset U\text{ and }\partial D_i\subset V_i\subset \overline{V_i}\subset U_i, \forall i\in [\![1,m]\!].    
    \end{equation*}
    Moreover, for $i\in [\![1,m]\!]$, by \cite[Lemma 8.18]{MR1681462} there is a cut-off function $\psi_i\colon [0,T]\times\R^d\to \R$ of class $\mathcal{C}^\infty$ such that $\psi_i = 1$ on $\overline{V_i}$ and $\psi_i = 0$ on $[0,T]\times \R^d\setminus U_i$. Similarly, we take $\psi\colon [0,T]\times\R^d\to \R$ such that $\psi = 1$ on $\overline{V}$ and $\psi = 0$ on $[0,T]\times \R^d\setminus U$. Then, it is enough to take $ \Phi = \Psi\psi + \sum_{i=1}^m g_i\psi_i$  and $\mu := \min\{\gamma,\eta_1,...,\eta_m\}$, to check that \ref{regular-stand-cond} holds. On $\partial C$ the normal cone is that of $C(t)$ and $\Phi=\Psi$ locally.
On $\partial D_i$ the normal cone is $-\R_+\nabla_x g_i(t,x)$ and $\Phi=g_i$ locally,
so the bound is $-\eta_i\|v\|$ for each such outward normal $v$.\qedsym

\section{Proof of Theorem \ref{main-thm-exist-uniqueness}}\label{appendix-proof-main-exist-thm}
Throughout, $\Phi$ and $\mu$ are given by $(\boldsymbol{H}_3)$, $\beta:=\mu\rho$, and $c>0$ denotes
a constant depending only on the standing data, which may change from line to line. Define
\[
\mathscr{C}:=\Big\{X\in L^2\big(\Omega;\mathcal{C}([0,T];\mathbb{R}^d)\big) :\ X \text{ is adapted and } X_t\in C(t)\ \ \forall t\in[0,T]\Big\},
\]
\[
\|X\|_{\mathscr{C}}:=\mathbb{E}\Big(\sup_{t\in[0,T]}\|X_t\|^2\Big)^{1/2}.
\]
We have $(\mathscr{C}, \|\cdot \|_{\mathscr{C}})$ is a Banach space. For $X\in\mathscr{C}$ set
\[
\Psi(X)_t:=K_t+\int_0^t b(s,X_s)\,ds+\int_0^t\sigma(s,X_s)\,dB_s ,
\]
where $K$ is the unique continuous process of bounded variation such that $K_0=\xi$, $\Psi(X)_t\in C(t)$
for all $t$, and
\[
\frac{dK_t}{|dK_t|}\in -N^P\big(C(t);\Psi(X)_t\big)\quad |dK|\text{-a.e.}
\]
Existence and uniqueness of $K$ follow from \cite[Prop.~4.3, Prop.~4.6 \& Thm.~5.2]{sto-sweep-proc2026}, and
$\Psi(X)\in\mathscr{C}$ because $\Psi(X)_t\in C(t)$ for all $t$. A strong solution of~\eqref{eqn-sweep-sto1} is
exactly a fixed point of $\Psi$. Let $X^1,X^2\in\mathscr{C}$ and, for $i=1,2$, let $(Y^i,K^i)$ be continuous adapted processes such that
$Y^i_t\in C(t)$ for all $t$, $K^i$ has bounded variation, $K^1_0=K^2_0=\xi$, and
\[
Y^i_t=K^i_t+\int_0^t b(s,X^i_s)\,ds+\int_0^t\sigma(s,X^i_s)\,dB_s,
\qquad
\frac{dK^i}{|dK^i|}\in -N^P\big(C(t);Y^i_t\big)\ \ |dK^i|\text{-a.e.}
\]
We are going to prove that there exists $S>0$, depending only on the standing data, such that for all $t\in[0,T]$,
\begin{equation}\label{eq:key}
\mathbb{E}\Big[\sup_{s\le t}\|Y^1_s-Y^2_s\|^2\Big]\le S\int_0^t\mathbb{E}\Big[\sup_{r\le s}\|X^1_r-X^2_r\|^2\Big]\,ds .
\end{equation}
Set $V:=Y^1-Y^2$ and $\Delta:=X^1-X^2$, so that $V_0=0$. Write
$b^i_r:=b(r,X^i_r)$, $\sigma^i_r:=\sigma(r,X^i_r)$, $g^i_r:=\nabla_x\Phi(r,Y^i_r)$, and
\[
U_r:=\Phi(r,Y^1_r)+\Phi(r,Y^2_r),\qquad w_r:=e^{-U_r/\beta},\qquad A_r:=w_r\|V_r\|^2 .
\]
By Remark~\ref{bounded-coefficients}, there is $m\in(0,1]$ with $m\le w_r\le m^{-1}$, so $\|V_r\|^2\le A_r/m$. By It\^o's formula,
\[
dU_r=\lambda_r\,dr+\langle\eta_r,dB_r\rangle+\langle g^1_r,dK^1_r\rangle+\langle g^2_r,dK^2_r\rangle,
\]
where
\[
\lambda_r:=\sum_{i=1}^2\Big(\partial_r\Phi(r,Y^i_r)+\langle g^i_r,b^i_r\rangle
+\tfrac12\operatorname{tr}\big((\sigma^i_r)^{\top}D^2_x\Phi(r,Y^i_r)\,\sigma^i_r\big)\Big),
\qquad
\eta_r:=\sum_{i=1}^2(\sigma^i_r)^{\top}g^i_r ,
\]
and $\lambda,\eta$ are bounded by Remarks \ref{bounded-coefficients} \& \ref{boundedness-b-sigma}. Applying It\^o's Formula and product rule, it yields
$dA_r=D_r\,dr+\langle H_r,dB_r\rangle+dR_r$, where
\begin{align*}
\frac{D_r}{w_r}&=2\langle V_r,b^1_r-b^2_r\rangle+\|\sigma^1_r-\sigma^2_r\|_{\text{HS}}^2
+\|V_r\|^2\Big(\frac{\|\eta_r\|^2}{2\beta^2}-\frac{\lambda_r}{\beta}\Big)
-\frac{2}{\beta}\big\langle\eta_r,(\sigma^1_r-\sigma^2_r)^{\top}V_r\big\rangle,\\
H_r&=w_r\Big[\,2(\sigma^1_r-\sigma^2_r)^{\top}V_r-\frac{\|V_r\|^2}{\beta}\,\eta_r\Big],\\
dR_r&=w_r\Big[\,2\langle V_r,dK^1_r-dK^2_r\rangle
-\frac{\|V_r\|^2}{\beta}\Big(\langle g^1_r,dK^1_r\rangle+\langle g^2_r,dK^2_r\rangle\Big)\Big].
\end{align*}
Since $Y^1_r,Y^2_r\in C(r)$ and $C(r)$ is $\rho$-uniformly prox-regular, \eqref{eq:prox_set_inequality} applied at
$Y^1_r$ and at $Y^2_r$ gives
\[
2\langle V_r,dK^1_r-dK^2_r\rangle\le\frac{\|V_r\|^2}{\rho}\big(|dK^1_r|+|dK^2_r|\big).
\]
By $(\boldsymbol{H}_3)$, $\langle g^1_r,dK^1_r\rangle+\langle g^2_r,dK^2_r\rangle\ge\mu\big(|dK^1_r|+|dK^2_r|\big)$.
Hence, since $\beta=\mu\rho$, $dR_r\leq 0$.
By the Lipschitz assumptions, $\|b^1_r-b^2_r\|+\|\sigma^1_r-\sigma^2_r\|_{HS}\le c\|\Delta_r\|$ and
$\|(\sigma^1_r-\sigma^2_r)^{\top}V_r\|\le c\|\Delta_r\|\,\|V_r\|$. Together with the boundedness of
$\lambda$, $\eta$ and $w$, this gives
\[
|D_r|\le c\big(A_r+\|\Delta_r\|^2\big),\qquad \|H_r\|\le c\big(\|\Delta_r\|A_r^{1/2}+A_r\big).
\]
Setting $A^*(t):=\sup_{s\le t}A_s$, we obtain
\begin{equation}\label{eq:Hbound}
\|H_r\|^2\le c\,A^*(t)\big(\|\Delta_r\|^2+A_r\big),\qquad r\le t .
\end{equation}
Since $A_0=0$ and $R$ is nonincreasing,
\[
A^*(t)\le\int_0^t|D_r|\,dr+\sup_{s\le t}\Big|\int_0^s\langle H_r,dB_r\rangle\Big| .
\]
As $H$ is bounded, the stochastic integral is a true martingale. By the BDG inequality, \eqref{eq:Hbound} and Young's inequality,
{\footnotesize
\[
\mathbb{E}\Big[\sup_{s\le t}\Big|\int_0^s\langle H_r,dB_r\rangle\Big|\Big]
\le C_1\,\mathbb{E}\Big[\Big(\int_0^t\|H_r\|^2dr\Big)^{1/2}\Big]
\le\frac12\,\mathbb{E}\big[A^*(t)\big]+c\int_0^t\mathbb{E}\big[\|\Delta_r\|^2+A_r\big]\,dr .
\]}
Since $A^*$ is bounded, the term $\frac12\mathbb{E}[A^*(t)]$ can be absorbed into the left-hand side, and
because $A_r\le A^*(r)$,
\[
\mathbb{E}\big[A^*(t)\big]\le c\int_0^t\Big(\mathbb{E}\big[A^*(r)\big]+\mathbb{E}\sup_{u\le r}\|\Delta_u\|^2\Big)dr .
\]
Gronwall's lemma yields
$\mathbb{E}[A^*(t)]\le c\,e^{ct}\int_0^t\mathbb{E}(\sup_{u\le r}\|\Delta_u\|^2)dr$.
Finally, given that $\sup_{s\le t}\|V_s\|^2\le A^*(t)/m$, we arrive to \eqref{eq:key}. Writing
\[
\delta_n(t):=\mathbb{E}\Big(\sup_{s\le t}\big\|\Psi^{n}(X^1)_s-\Psi^{n}(X^2)_s\big\|^2\Big),
\]
estimate~\eqref{eq:key} reads $\delta_{n+1}(t)\le S\int_0^t\delta_n(s)\,ds$. By induction,
\[
\big\|\Psi^{n}(X^1)-\Psi^{n}(X^2)\big\|_{\mathscr{C}}^2=\delta_n(T)\le\frac{(ST)^n}{n!}\,\|X^1-X^2\|_{\mathscr{C}}^2 .
\]
Choose $N\in\mathbb{N}$ such that $(ST)^N/N!<1$. By \cite[Corollary 1.3]{MR3967045}, $\Psi$ has a unique fixed point $X^*\in \mathscr{C}$. Setting
\[
K^*:=X^*-\int_0^{\cdot}b(s,X^*_s)\,ds-\int_0^{\cdot}\sigma(s,X^*_s)\,dB_s ,
\]
the pair $(X^*,K^*)$ is adapted and is a strong solution of~\eqref{eqn-sweep-sto1}. The uniqueness follows by the same argument given in \cite[Theorem 6.5]{sto-sweep-proc2026}. \qedsym

\end{document}